\documentclass[preprint,12pt]{elsarticle}

\usepackage{amsmath,amssymb,amsthm,mathtools,microtype,tikz-cd,hyperref}
\hypersetup{hidelinks}
\usepackage{tikz-cd}

\newtheorem{maintheorem}{Theorem}

\newtheorem{theorem}{Theorem}[section]
\newtheorem{lemma}[theorem]{Lemma}
\newtheorem{proposition}[theorem]{Proposition}
\newtheorem{corollary}[theorem]{Corollary}
\theoremstyle{definition}
\newtheorem{definition}[theorem]{Definition}
\newtheorem{example}[theorem]{Example}
\newtheorem{remark}[theorem]{Remark}
\newtheorem{reminder}[theorem]{Reminder}

\journal{}

\begin{document}

\begin{frontmatter}

\title{Cotorsion pairs and hearts in \texorpdfstring{\(s\)}{s}-recollements}

\author[inst1]{Qikai Wang\corref{cor1}}
\ead{wangqikai@westlake.edu.cn}
\cortext[cor1]{Corresponding author.}

\affiliation[inst1]{organization={Westlake University},
            city={Hangzhou},
            postcode={310030},
            country={China}}

\begin{abstract}
We study the gluing of cotorsion pairs and their hearts in an \(s\)-recollement of extriangulated categories \((\mathcal{A},\mathcal{B},\mathcal{C})\). First, whenever complete cotorsion pairs on \(\mathcal{A}\) and \(\mathcal{C}\) can be glued to a complete cotorsion pair in \(\mathcal{B}\), their abelian hearts form an abelian recollement. Next, we introduce \emph{normalized} \(s\)-recollements, in which complete cotorsion pairs on \(\mathcal{A}\) and \(\mathcal{C}\) can always be glued. Conversely, when \(\mathcal{A}\) is Krull--Schmidt, we characterize when a complete cotorsion pair in \(\mathcal{B}\) induces complete cotorsion pairs on \(\mathcal{A}\) and \(\mathcal{C}\). More generally, assuming only that \(\mathcal{A}\) is idempotent complete, we establish an exchange-ring criterion for the completeness of the induced cotorsion pair on \(\mathcal{A}\), and construct a triangulated counterexample showing that idempotent completeness alone does not suffice. Finally, we extend the heart construction to twin cotorsion pairs and characterize when the three quasi-abelian hearts form a recollement.
\end{abstract}


\end{frontmatter}

\section{Introduction}\label{sec:introduction}

A recollement of categories consists of three categories \(\mathcal{A},\mathcal{B},\mathcal{C}\) linked by six functors
\begin{center}
    \begin{tikzcd}
        \mathcal{A} \arrow[rr, "i_*"] &  & \mathcal{B} \arrow[rr, "j^*"] \arrow[ll, "i^!"', bend left=49] \arrow[ll, "i^*"', bend right=49] &  & \mathcal{C} \arrow[ll, "j_*"', bend left=49] \arrow[ll, "j_!"', bend right=49]
    \end{tikzcd}
\end{center}
forming two adjoint triples \(i^*\dashv i_*\dashv i^!\) and \(j_!\dashv j^*\dashv j_*\) with \(i_*,j_!,j_*\) fully faithful and \(\operatorname{Im} i_*=\ker j^*\). Given complete cotorsion pairs \((\mathcal{U}_{\mathcal{A}},\mathcal{V}_{\mathcal{A}})\) on \(\mathcal{A}\) and \((\mathcal{U}_{\mathcal{C}},\mathcal{V}_{\mathcal{C}})\) on \(\mathcal{C}\), one defines two subcategories of \(\mathcal{B}\) by taking the inverse images
\[
    \mathcal{U}_{\mathcal{B}}=\{X\in\mathcal{B}:i^*X\in\mathcal{U}_{\mathcal{A}},\ j^*X\in\mathcal{U}_{\mathcal{C}}\},\
    \mathcal{V}_{\mathcal{B}}=\{X\in\mathcal{B}:i^!X\in\mathcal{V}_{\mathcal{A}},\ j^*X\in\mathcal{V}_{\mathcal{C}}\}.
\]
Two questions arise. First, when do \((\mathcal{U}_{\mathcal{B}},\mathcal{V}_{\mathcal{B}})\) form a complete cotorsion pair in \(\mathcal{B}\), and conversely, when can a given complete cotorsion pair in \(\mathcal{B}\) be reconstructed from its induced classes in \(\mathcal{A}\) and \(\mathcal{C}\)? Second, when \((\mathcal{U}_{\mathcal{B}},\mathcal{V}_{\mathcal{B}})\) is a complete cotorsion pair in \(\mathcal{B}\), do the abelian hearts of \((\mathcal{U}_{\mathcal{A}},\mathcal{V}_{\mathcal{A}})\), \((\mathcal{U}_{\mathcal{B}},\mathcal{V}_{\mathcal{B}})\), and \((\mathcal{U}_{\mathcal{C}},\mathcal{V}_{\mathcal{C}})\) themselves form an abelian recollement?

In triangulated categories, the gluing of cotorsion pairs was studied by Chen \cite{Chen}, and the gluing of ideal cotorsion pairs by Wang and Zhu \cite{WZ}. For extriangulated categories, Wang, Wei and Zhang \cite[Theorem 4.4(1)]{WWZ} constructed glued cotorsion pairs under exactness assumptions together with enough projectives or injectives; in particular, part~(1)(ii) assumes that \(\mathcal{B}\) has enough projectives and that \(i^!,j_!,i^*\) are exact. Ma and Zhou \cite[Theorem 5.3]{MZ} considered the converse problem: starting from a complete cotorsion pair in \(\mathcal{B}\), they obtained cotorsion pairs on \(\mathcal{A}\) and \(\mathcal{C}\) and an abelian recollement of hearts by direct restriction of the six functors, assuming exactness of \(i^*,i^!\) together with six subcategory-preservation conditions.

In this paper we work with \(s\)-recollements of extriangulated categories as defined by Mendoza, Santiago and Velasco \cite[Definition 4.6]{MSV} (recalled in Reminder~\ref{rem:weak}). We choose this framework because its axioms provide a conflation ending in the unit \(X\to i_*i^*X\) and a conflation beginning with the counit \(i_*i^!X\to X\) for every \(X\in\mathcal{B}\). However, those axioms do not force the remaining terms of these conflations to be \(j_!j^*X\) and \(j_*j^*X\) with their adjunction maps; when they do, we call the \(s\)-recollement \emph{normalized} (Definition~\ref{def:norm}). As Example~\ref{ex:weak} shows, without normalization even orthogonality of \((\mathcal{U}_{\mathcal{B}},\mathcal{V}_{\mathcal{B}})\) may fail. For the hearts, however, the original axioms suffice.

The six functors of the recollement may not preserve the preheart subcategories. Instead of restricting them directly, we compose each of the six functors with the canonical heart functor of its codomain (see Reminder~\ref{rem:heart}). An extriangulated adjunction induces an adjunction on the hearts whenever its left adjoint preserves the left cotorsion class and its right adjoint preserves the right cotorsion class; by construction, \(\mathcal{U}_{\mathcal{B}}\) and \(\mathcal{V}_{\mathcal{B}}\) satisfy these inclusions for all four adjunctions.

\begin{maintheorem}[Heart gluing]\label{thm:main}
    Let \(\mathcal{A},\mathcal{B},\mathcal{C}\) form an \(s\)-recollement, and let \((\mathcal{U}_{\mathcal{A}},\mathcal{V}_{\mathcal{A}})\) and \((\mathcal{U}_{\mathcal{C}},\mathcal{V}_{\mathcal{C}})\) be complete cotorsion pairs on \(\mathcal{A}\) and \(\mathcal{C}\). If the glued classes \((\mathcal{U}_{\mathcal{B}},\mathcal{V}_{\mathcal{B}})\) form a complete cotorsion pair in \(\mathcal{B}\), then composing each of the six recollement functors with the heart functor of its codomain induces six functors between the abelian hearts that form an abelian recollement.
\end{maintheorem}

Theorem~\ref{thm:main} requires no normalization (see Remark~\ref{rem:weak-suffices}). When \((\mathcal{U}_{\mathcal{B}},\mathcal{V}_{\mathcal{B}})\) is a complete glued cotorsion pair in \(\mathcal{B}\), four of the six subcategory inclusions appearing in Ma and Zhou \cite[Theorem 5.3]{MZ} are not needed in Theorem~\ref{thm:main}; in Section~\ref{sec:hearts} we reformulate those six conditions in terms of the classes in \(\mathcal{A}\) and \(\mathcal{C}\) and exhibit a type \(A_2\) example with ten indecomposable objects and three nonzero hearts in which two of these conditions fail.

Because Theorem~\ref{thm:main} assumes that \((\mathcal{U}_{\mathcal{B}},\mathcal{V}_{\mathcal{B}})\) is complete, we next determine when gluing and reconstruction hold. In a normalized \(s\)-recollement, the extension adjunction (Lemma~\ref{lem:extadj}) removes the need for enough projectives in gluing, while two closure conditions characterize reconstruction.

\begin{maintheorem}[Gluing and reconstruction; Theorems~\ref{thm:glue} and~\ref{thm:reconstruct}]\label{thm:glue-reconstruct}
    Suppose the \(s\)-recollement is normalized.
    \begin{enumerate}
        \item For any complete cotorsion pairs \((\mathcal{U}_{\mathcal{A}},\mathcal{V}_{\mathcal{A}})\) and \((\mathcal{U}_{\mathcal{C}},\mathcal{V}_{\mathcal{C}})\), the glued classes \((\mathcal{U}_{\mathcal{B}},\mathcal{V}_{\mathcal{B}})\) form a complete cotorsion pair in \(\mathcal{B}\), and \(i^*\mathcal{U}_{\mathcal{B}}=\mathcal{U}_{\mathcal{A}}\), \(i^!\mathcal{V}_{\mathcal{B}}=\mathcal{V}_{\mathcal{A}}\), \(j^*\mathcal{U}_{\mathcal{B}}=\mathcal{U}_{\mathcal{C}}\), \(j^*\mathcal{V}_{\mathcal{B}}=\mathcal{V}_{\mathcal{C}}\).
        \item Conversely, let \((\mathcal{U},\mathcal{V})\) be a complete cotorsion pair in \(\mathcal{B}\) satisfying \(i_*i^*\mathcal{U}\subseteq\mathcal{U}\) and \(j_*j^*\mathcal{V}\subseteq\mathcal{V}\). Then \((j^*\mathcal{U},j^*\mathcal{V})\) is a complete cotorsion pair in \(\mathcal{C}\), \((i^*\mathcal{U},i^!\mathcal{V})\) is a cotorsion pair in \(\mathcal{A}\), and \(\mathcal{U},\mathcal{V}\) are recovered as the inverse images of \((i^*\mathcal{U},i^!\mathcal{V})\) and \((j^*\mathcal{U},j^*\mathcal{V})\). If moreover \(\mathcal{A}\) is Krull--Schmidt, then \((i^*\mathcal{U},i^!\mathcal{V})\) is also complete, and these two closure conditions are necessary and sufficient for \((\mathcal{U},\mathcal{V})\) to be glued from complete cotorsion pairs on \(\mathcal{A}\) and \(\mathcal{C}\).
    \end{enumerate}
\end{maintheorem}

The two closure conditions in Theorem~\ref{thm:glue-reconstruct}(2) are independent, as we verify in a subcategory of type \(A_2\) with seven indecomposable objects (Examples~\ref{ex:left} and~\ref{ex:right}). To obtain completeness of \((i^*\mathcal{U},i^!\mathcal{V})\) without the Krull--Schmidt assumption, note that \((\mathcal{U},\mathcal{V})\) always yields a special right approximation of \(A\oplus i^*j_*W\) for some \(W\in\mathcal{W}_{\mathcal{C}}=j^*\mathcal{U}\cap j^*\mathcal{V}\), so the problem reduces to splitting off the summand \(A\). Our third main result gives a ring-theoretic sufficient condition for splitting and shows that idempotent completeness alone does not suffice.

\begin{maintheorem}[Left special approximations; Theorems~\ref{thm:exchange} and~\ref{thm:node}]\label{thm:left-approx}
    Suppose the \(s\)-recollement is normalized, \((\mathcal{U},\mathcal{V})\) is a complete cotorsion pair in \(\mathcal{B}\) satisfying \(i_*i^*\mathcal{U}\subseteq\mathcal{U}\) and \(j_*j^*\mathcal{V}\subseteq\mathcal{V}\), and \(\mathcal{A}\) is idempotent complete.
    \begin{enumerate}
        \item If for every \(A\in\mathcal{A}\) one can choose \(W\in\mathcal{W}_{\mathcal{C}}:=j^*\mathcal{U}\cap j^*\mathcal{V}\) and a conflation \(K\to D\to A\oplus i^*j_*W\) with \(K\in i^!\mathcal{V}\), \(D\in i^*\mathcal{U}\), and \(\operatorname{End}_{\mathcal{A}}(D)\) an exchange ring, then \((i^*\mathcal{U},i^!\mathcal{V})\) is complete and, together with \((j^*\mathcal{U},j^*\mathcal{V})\), recovers \((\mathcal{U},\mathcal{V})\) by gluing.
        \item Idempotent completeness of all three categories alone does not suffice: there exists a normalized recollement of essentially small idempotent-complete triangulated categories with a complete cotorsion pair in \(\mathcal{B}\) satisfying both closure conditions such that some objects of \(\mathcal{A}\) admit neither a left nor a right special approximation.
    \end{enumerate}
\end{maintheorem}

The counterexample in Theorem~\ref{thm:left-approx}(2) is built from the non-complete cotorsion pair of He and Zhang \cite[Theorem 2.2]{HZ} on the nodal curve of Bondarko and Sosnilo \cite{BS}.

Finally, we extend Theorem~\ref{thm:main} to \emph{twin} cotorsion pairs \((\mathcal S,\mathcal{T}),(\mathcal{U},\mathcal{V})\) with \(\mathcal S\subseteq\mathcal{U}\), whose Liu--Nakaoka hearts are quasi-abelian \cite{LYZ} rather than abelian in general. When both constituent pairs can be glued to complete cotorsion pairs in \(\mathcal{B}\), the six heart functors still form adjoint triples \(I^*\dashv I_*\dashv I^!\) and \(J_!\dashv J^*\dashv J_*\) with \(I_*,J_!,J_*\) fully faithful and \(I_*,J^*\) preserving kernels and cokernels (Proposition~\ref{prop:twin-adj}). The main obstruction concerns the equality \(\ker J^*=\operatorname{Im} I_*\). Recall that a morphism is a \emph{bimorphism} if it is both monic and epic, and a category is \emph{balanced} if every bimorphism in it is invertible.

\begin{maintheorem}[Twin heart comparison]\label{thm:twin-intro}
    Suppose an \(s\)-recollement is equipped with twin cotorsion pairs on \(\mathcal{A}\) and \(\mathcal{C}\) whose two constituent pairs can be glued to complete cotorsion pairs in \(\mathcal{B}\). Then for each \(Z\in\ker J^*\), the counit \(p:I_*I^!Z\to Z\) and unit \(m:Z\to I_*I^*Z\) are bimorphisms, their composite lifts uniquely to a bimorphism \(r_Z:I^!Z\to I^*Z\) in \(\mathcal{H}_{\mathcal{A}}\), and
    \[
        Z\in\operatorname{Im} I_* \quad\Longleftrightarrow\quad r_Z\text{ is invertible}.
    \]
    In particular, \(\ker J^*=\operatorname{Im} I_*\) whenever \(\mathcal{H}_{\mathcal{A}}\) is balanced (equivalently, abelian), and if all three hearts are abelian the six induced functors form an abelian recollement.
\end{maintheorem}

We also give a criterion for morphisms vanishing under \(J^*\) to factor through \(\operatorname{Im} I_*\) (Proposition~\ref{prop:lift}), illustrate both failure and recovery of \(\ker J^*=\operatorname{Im} I_*\) for a fixed non-balanced heart \(\mathcal{H}_{\mathcal{A}}\) over a fork quiver, and show that the category of finite-dimensional representations of the \(r\)-Kronecker quiver arises as the heart of a strict twin cotorsion pair (Proposition~\ref{thm:kronecker}).

Section~\ref{sec:setup} fixes our conventions, recalls extriangulated \(s\)-recollements and hearts, and characterizes normalization. Section~\ref{sec:cotorsion} proves the gluing and Krull--Schmidt reconstruction theorems, illustrates the independence of the two closure conditions in type \(A_2\), and establishes the exchange criterion and the counterexample constructed from a nodal curve. Section~\ref{sec:hearts} proves Theorem~\ref{thm:main}, compares our hypotheses with the six preservation conditions of Ma and Zhou \cite{MZ}, and works out the type \(A_2\) heart example with ten indecomposable objects. Section~\ref{sec:twins} introduces the comparison bimorphism, the criterion for morphisms to factor through \(\operatorname{Im} I_*\), the fork quiver examples, and the realization of \(\operatorname{rep}_k Q_r\) as a twin heart.

\section{Preliminaries and normalized \texorpdfstring{\(s\)}{s}-recollements}\label{sec:setup}

\subsection{Conventions, extension adjunction, and hearts}
Throughout, we work with extriangulated categories as defined by Nakaoka and Palu \cite{NP}. We reserve \(\mathcal{D},\mathcal{D}'\) for general extriangulated categories, and \(\mathcal{A},\mathcal{B},\mathcal{C}\) for the left, middle, and right categories of a recollement. All subcategories are full and closed under isomorphisms, and cotorsion classes are also closed under direct summands. We write a conflation as \(X\to Y\to Z\) when the extension \(\delta\in\mathbb{E}(Z,X)\) is clear from the context, and we use the Hom--extension exact sequences and the composition axiom (ET4) together with its dual. For an extension \(\delta\in\mathbb{E}(Z,X)\) and morphisms \(f:Z'\to Z\) and \(g:X\to X'\), we write \(f^*\delta:=\mathbb{E}(f,X)(\delta)\in\mathbb{E}(Z',X)\) and \(g_*\delta:=\mathbb{E}(Z,g)(\delta)\in\mathbb{E}(Z,X')\) for the induced extensions. In a conflation whose first (respectively last) term is zero, the second (respectively first) morphism is invertible. Weak idempotent completeness will be used in the form (WIC) of \cite[Condition 5.8]{NP}.

We write \(F\dashv G\) for an adjoint pair with \(F\) left adjoint to \(G\). An \emph{extriangulated adjunction} \(F:\mathcal{D}\rightleftarrows\mathcal{D}':G\) is an adjunction of extriangulated functors whose unit and counit are extriangulated natural transformations. The following special case of \cite[Proposition A.8]{AMP} will be used repeatedly.

\begin{lemma}[Extension adjunction]\label{lem:extadj}
For an extriangulated adjunction \(F:\mathcal{D}\rightleftarrows\mathcal{D}':G\) and objects \(X\in\mathcal{D}\), \(Y\in\mathcal{D}'\), there is a natural isomorphism
\begin{equation}\label{eq:extadj}
 \mathbb{E}_{\mathcal{D}'}(FX,Y)\cong \mathbb{E}_{\mathcal{D}}(X,GY).
\end{equation}
\end{lemma}
\begin{proof}
Let \(\eta:1\to GF\) and \(\epsilon:FG\to1\) be the unit and counit. The maps on extensions are given by \(\delta\mapsto\eta_X^*G(\delta)\) and \(\xi\mapsto(\epsilon_Y)_*F(\xi)\). By naturality and the fact that \(\eta\) and \(\epsilon\) are extriangulated natural transformations,
\[
 (\epsilon_Y)_*F(\eta_X^*G\delta)
 =(F\eta_X)^*(\epsilon_{FX})^*\delta=\delta,\ 
 \eta_X^*G((\epsilon_Y)_*F\xi)
 =(G\epsilon_Y)_*(\eta_{GY})_*\xi=\xi,
\]
where the last equalities are the triangle identities. Both maps are natural in \(X\) and \(Y\).
\end{proof}

\begin{reminder}\label{rem:weak}
Following \cite[Definition 4.6]{MSV}, an \emph{\(s\)-recollement} consists of three extriangulated categories \(\mathcal{A},\mathcal{B},\mathcal{C}\), with \(\mathcal{B}\) admitting negative first extensions, and functors
\begin{center}
    \begin{tikzcd}
        \mathcal{A} \arrow[rr, "i_*"] &  & \mathcal{B} \arrow[rr, "j^*"] \arrow[ll, "i^!"', bend left=49] \arrow[ll, "i^*"', bend right=49] &  & \mathcal{C} \arrow[ll, "j_*"', bend left=49] \arrow[ll, "j_!"', bend right=49]
    \end{tikzcd}
\end{center}
forming extriangulated adjoint triples \(i^*\dashv i_*\dashv i^!\) and \(j_!\dashv j^*\dashv j_*\), with \(i_*,j_!,j_*\) fully faithful, such that \(\operatorname{Im} i_*=\ker j^*\),
\[
 \mathbb{E}^{-1}_{\mathcal{B}}(\ker i^*,\operatorname{Im} i_*)=0,\qquad
 \mathbb{E}^{-1}_{\mathcal{B}}(\operatorname{Im} i_*,\ker i^!)=0,
\]
and for every \(X\in\mathcal{B}\) the unit \(X\to i_*i^*X\) is a deflation and the counit \(i_*i^!X\to X\) is an inflation. Here and below, for an additive functor \(K\), we write \(\ker K\) for the full subcategory of objects sent to zero and \(\operatorname{Im} K\) for its essential image.
\end{reminder}

By adjunction and full faithfulness, we have \(i^*i_*\cong 1\cong i^!i_*\), \(j^*j_!\cong 1\cong j^*j_*\), \(j^*i_*=0\), and \(i^*j_!=0=i^!j_*\) (the last two identities follow from the Hom adjunctions and Yoneda's lemma).

\begin{definition}\label{def:norm}
An \(s\)-recollement is \emph{normalized} if the units and counits of its adjunctions fit into conflations
\begin{equation}\label{eq:standard}
 j_!j^*X\longrightarrow X\longrightarrow i_*i^*X,\qquad
 i_*i^!X\longrightarrow X\longrightarrow j_*j^*X
\end{equation}
for every \(X\in\mathcal{B}\).
\end{definition}

In an arbitrary \(s\)-recollement, the final axiom of Reminder~\ref{rem:weak} yields only conflations
\begin{equation}\label{eq:weakconf}
 T_X\longrightarrow X\longrightarrow i_*i^*X,\qquad
 i_*i^!X\longrightarrow X\longrightarrow F_X.
\end{equation}
Applying \(i^*\) to the first conflation, \(i^!\) to the second, and \(j^*\) to both yields
\begin{equation}\label{eq:weakterms}
 i^*T_X=0=i^!F_X,\qquad j^*T_X\cong j^*X\cong j^*F_X.
\end{equation}
Thus \(j^*T_X\), \(j^*X\), and \(j^*F_X\) are isomorphic in \(\mathcal{C}\), whereas identifying \(T_X\) with \(j_!j^*X\) and \(F_X\) with \(j_*j^*X\) in \(\mathcal{B}\) is a strictly stronger condition, as Example~\ref{ex:weak} shows.

\begin{reminder}\label{rem:heart}
Let \(\mathcal{D}\) be an extriangulated category. For a subcategory \(\mathcal X\subseteq\mathcal{D}\), we define its left and right extension orthogonals by
\[
 {}^{\perp_{\mathbb{E}}}\mathcal X=\{D\in\mathcal{D}:\mathbb{E}(D,\mathcal X)=0\},\qquad
 \mathcal X^{\perp_{\mathbb{E}}}=\{D\in\mathcal{D}:\mathbb{E}(\mathcal X,D)=0\}.
\]
A \emph{cotorsion pair} \((\mathcal{U},\mathcal{V})\) in \(\mathcal{D}\) is a pair of subcategories satisfying \(\mathcal{U}={}^{\perp_{\mathbb{E}}}\mathcal{V}\) and \(\mathcal{V}=\mathcal{U}^{\perp_{\mathbb{E}}}\). It is \emph{complete} if every \(X\in\mathcal{D}\) admits conflations
\[
 V_X\to U_X\to X,\qquad X\to V^X\to U^X
\]
with \(U_X,U^X\in\mathcal{U}\) and \(V_X,V^X\in\mathcal{V}\), called \emph{special right \(\mathcal{U}\)-} and \emph{special left \(\mathcal{V}\)-approximations} of \(X\) (conversely, subcategories closed under direct summands and extensions satisfying \(\mathbb{E}(\mathcal{U},\mathcal{V})=0\) and admitting these two conflations for every \(X\in\mathcal{D}\) form a complete cotorsion pair). More generally, for a subcategory \(\mathcal X\subseteq\mathcal{D}\), a morphism \(q:U\to A\) with \(U\in\mathcal X\) is a \emph{right \(\mathcal X\)-approximation} of \(A\) if every morphism \(U'\to A\) with \(U'\in\mathcal X\) factors through \(q\), and is \emph{right minimal} if every \(h\in\operatorname{End}_{\mathcal{D}}(U)\) satisfying \(qh=q\) is invertible; left approximations and left minimality are defined dually. By the extriangulated Wakamatsu lemma \cite[Lemma 2.3]{CZZ}, in a Krull--Schmidt extriangulated category, if \(\mathcal X\) is extension closed and \(K\to U\xrightarrow{q}A\) is a conflation in which \(q\) is a right minimal \(\mathcal X\)-approximation, then \(\mathbb{E}(\mathcal X,K)=0\) (dually for left minimal approximations).

Suppose now that \((\mathcal{U},\mathcal{V})\) is a complete cotorsion pair. Following \cite[Definitions 2.5--2.6]{LN}, we set \(\mathcal{W}=\mathcal{U}\cap\mathcal{V}\) (the \emph{core} of \((\mathcal{U},\mathcal{V})\)) and define
\[
\begin{aligned}
 \mathcal{D}^-&=\{X\in\mathcal{D}:\text{there exists a conflation }X\to W\to U\text{ with }W\in\mathcal{W},\ U\in\mathcal{U}\},\\
 \mathcal{D}^+&=\{X\in\mathcal{D}:\text{there exists a conflation }V\to W\to X\text{ with }W\in\mathcal{W},\ V\in\mathcal{V}\}.
\end{aligned}
\]
We write \(P_{\mathcal{D}}=\mathcal{D}^-\cap\mathcal{D}^+\) for the \emph{preheart}, and \(\mathcal{H}_{\mathcal{D}}=P_{\mathcal{D}}/[\mathcal{W}]\) for the \emph{heart}, obtained as the additive ideal quotient by morphisms factoring through \(\mathcal{W}\). When considering cotorsion pairs on several categories (such as \(\mathcal{A},\mathcal{B},\mathcal{C}\) or \(\mathcal{D},\mathcal{D}'\)), we indicate the category by a subscript, writing \((\mathcal{U}_{\mathcal{D}},\mathcal{V}_{\mathcal{D}})\) and \(\mathcal{W}_{\mathcal{D}}=\mathcal{U}_{\mathcal{D}}\cap\mathcal{V}_{\mathcal{D}}\), and similarly for \(\mathcal{A},\mathcal{B},\mathcal{C},\mathcal{D}'\). For \(X\in\mathcal{D}\), we denote by \(\bar X\) its image in \(\mathcal{D}/[\mathcal{W}]\); when \(X\in P_{\mathcal{D}}\), we also view \(\bar X\) as an object of \(\mathcal{H}_{\mathcal{D}}\). By Liu and Nakaoka \cite[Theorems 3.2 and 3.5]{LN}, \(\mathcal{H}_{\mathcal{D}}\) is an abelian category and is equipped with a canonical cohomological functor \(H_{\mathcal{D}}:\mathcal{D}\to\mathcal{H}_{\mathcal{D}}\) whose restriction to \(P_{\mathcal{D}}\) identifies naturally with \(X\mapsto\bar X\); moreover, \(H_{\mathcal{D}}\) vanishes on both \(\mathcal{U}\) and \(\mathcal{V}\) \cite[Remark 2.35]{LN}.

In \(\mathcal{D}/[\mathcal{W}]\), the reflection \(\sigma^+\) is left adjoint to the inclusion \(\mathcal{D}^+/[\mathcal{W}]\hookrightarrow\mathcal{D}/[\mathcal{W}]\), and the coreflection \(\sigma^-\) is right adjoint to \(\mathcal{D}^-/[\mathcal{W}]\hookrightarrow\mathcal{D}/[\mathcal{W}]\) \cite[Corollary 2.16, Definition 2.18, and Proposition 2.19]{LN}. Following their notation, we write \(p_X:X\to X^+\) and \(m_X:X^-\to X\) for the reflection and coreflection morphisms in \(\mathcal{D}/[\mathcal{W}]\). If \(X\in\mathcal{D}^-\), then \(X^+\in P_{\mathcal{D}}\) and \(H_{\mathcal{D}} X\cong\overline{X^+}\); dually, if \(X\in\mathcal{D}^+\), then \(X^-\in P_{\mathcal{D}}\) and \(H_{\mathcal{D}} X\cong\overline{X^-}\) \cite[Proposition 2.33]{LN}. Consequently, for \(X\in\mathcal{D}^-\) and \(Y\in P_{\mathcal{D}}\) there is a natural bijection
\[
 \operatorname{Hom}_{\mathcal{H}_{\mathcal{D}}}(H_{\mathcal{D}} X,\bar Y)\cong \operatorname{Hom}_{\mathcal{D}}(X,Y)/[\mathcal{W}](X,Y),
\]
with the dual bijection for \(X\in P_{\mathcal{D}}\) and \(Y\in\mathcal{D}^+\).
\end{reminder}

Given complete cotorsion pairs \((\mathcal{U}_{\mathcal{A}},\mathcal{V}_{\mathcal{A}})\), \((\mathcal{U}_{\mathcal{B}},\mathcal{V}_{\mathcal{B}})\), and \((\mathcal{U}_{\mathcal{C}},\mathcal{V}_{\mathcal{C}})\) on \(\mathcal{A},\mathcal{B},\mathcal{C}\), we define six assignments on preheart representatives by composing each recollement functor with the heart functor of its codomain:
\[
\begin{array}{lll}
 I^*\bar X=H_{\mathcal{A}}(i^*X), & I_*\bar A=H_{\mathcal{B}}(i_*A), & I^!\bar X=H_{\mathcal{A}}(i^!X),\\
 J_!\bar C=H_{\mathcal{B}}(j_!C), & J^*\bar X=H_{\mathcal{C}}(j^*X), & J_*\bar C=H_{\mathcal{B}}(j_*C).
\end{array}
\]
We shall see in Section~\ref{sec:hearts} (and for twin cotorsion pairs in Section~\ref{sec:twins}) that these descend to well-defined additive functors between the hearts whenever \((\mathcal{U}_{\mathcal{B}},\mathcal{V}_{\mathcal{B}})\) is glued from \((\mathcal{U}_{\mathcal{A}},\mathcal{V}_{\mathcal{A}})\) and \((\mathcal{U}_{\mathcal{C}},\mathcal{V}_{\mathcal{C}})\).

\subsection{The two adjunction conflations and normalization}
Even when \(j^*\) detects zero objects, the counit \(j_!j^*X\to X\) can fail to be invertible on \(\ker i^*\). In the following exact category, normalization fails and cotorsion gluing also fails.

\begin{example}\label{ex:weak}
Fix a field \(k\); throughout the examples we write \(\operatorname{vect}_k\) for the category of finite-dimensional \(k\)-vector spaces and \(\operatorname{rep}_k Q\) for the category of finite-dimensional representations of a quiver \(Q\). Let \(Q\) be the Kronecker quiver with two arrows \(\alpha,\beta:1\to2\), write a representation as \(X=(X_1,X_2;\alpha_X,\beta_X)\), and let \(\mathcal{B}\) be the full subcategory of finite-dimensional representations \(X\) satisfying
\[
 X_2=\operatorname{Im}\alpha_X+\operatorname{Im}\beta_X.
\]
Then \(\mathcal{B}\) is closed under extensions: given a short exact sequence with both end terms in \(\mathcal{B}\), we first lift a presentation of an element in the quotient at vertex 2 as a sum of elements in \(\operatorname{Im}\alpha\) and \(\operatorname{Im}\beta\), and then express the remainder in the subobject in the same way. Since \(\mathcal{B}\) is also closed under direct summands, we endow it with the inherited exact structure. We set \(\mathcal{A}=0\), \(\mathcal{C}=\operatorname{vect}_k\), and \(j^*X=X_1\), whose left and right adjoints are \(j_!V=(V,V\oplus V;\iota_1,\iota_2)\) and \(j_*V=(V,0;0,0)\), where \(\iota_1(v)=(v,0)\) and \(\iota_2(v)=(0,v)\). Morphisms out of \(j_!V\) and into \(j_*V\) are determined uniquely by their components at vertex 1, so both \(j_!\) and \(j_*\) are fully faithful. The functor \(j^*\) is exact since exactness is determined vertexwise, while \(j_!\) and \(j_*\) are exact since \(\mathcal{C}=\operatorname{vect}_k\) is semisimple; the remaining three functors are zero. Their adjunction transformations are extriangulated by naturality on short exact sequences. Moreover, \(\ker j^*=0\), all negative extensions vanish, and \(X\to0\) and \(0\to X\) are a split deflation and a split inflation, verifying Reminder~\ref{rem:weak}. Yet \(j_!j^*S_1\not\cong S_1=(k,0;0,0)\), so the first conflation in \eqref{eq:standard} cannot exist.

Moreover, cotorsion gluing fails. Taking the whole category for both classes on \(\mathcal{A}\) and \(\mathcal{C}\) gives the pair \((\mathcal{B},\mathcal{B})\). Let \(M=(k,k;1,0)\) and \(N=(k^2,k^2;I,J)\), where \(I\) is the \(2\times 2\) identity matrix and \(J\) is the nilpotent matrix on \(k^2\) with standard basis \(e_1,e_2\) given by \(Je_2=e_1\) and \(Je_1=0\). Both objects lie in \(\mathcal{B}\). Including \(M\) via the first basis vector \(e_1\) at each vertex and projecting onto the second coordinate yields a short exact sequence \(0\to M\to N\to M\to0\) that does not split because \(\beta\) has rank zero on \(M\oplus M\) and rank one on \(N\). Hence \(\mathbb{E}_{\mathcal{B}}(M,M)\ne0\), so \((\mathcal{B},\mathcal{B})\) is not orthogonal.

To obtain an example with \(\mathcal{A}\ne0\) and \(\mathcal{C}\ne0\), replace \(\mathcal{A}\) by \(\operatorname{vect}_k\) and \(\mathcal{B}\) by \(\mathcal{B}\times\operatorname{vect}_k\), with \(i_*(L)=(0,L)\), \(i^*(X,L)=i^!(X,L)=L\), \(j^*(X,L)=X_1\), \(j_!V=((V,V\oplus V;\iota_1,\iota_2),0)\), and \(j_*V=((V,0;0,0),0)\); this yields a non-normalized \(s\)-recollement in which the pair \((\mathcal{B}\times\operatorname{vect}_k,\mathcal{B}\times\operatorname{vect}_k)\) is not orthogonal, since the non-split short exact sequence \(0\to(M,0)\to(N,0)\to(M,0)\to0\) gives \(\mathbb{E}((M,0),(M,0))\ne0\).
\end{example}

We next characterize when an \(s\)-recollement is normalized.

\begin{proposition}\label{prop:normal}
For an \(s\)-recollement, set \(\mathcal{T}=\ker i^*\) and \(\mathcal{F}=\ker i^!\). The following conditions are equivalent:
\begin{enumerate}
\item The recollement is normalized.
\item \(\operatorname{Im} j_!=\mathcal{T}\) and \(\operatorname{Im} j_*=\mathcal{F}\).
\item The restriction \(j^*|_{\mathcal{T}}\) reflects isomorphisms.
\item The restriction \(j^*|_{\mathcal{F}}\) reflects isomorphisms.
\end{enumerate}
\end{proposition}
\begin{proof}
Set \(\mathcal{N}=\operatorname{Im} i_*=\ker j^*\). By \cite[Proposition 4.7]{MSV}, \((\mathcal{T},\mathcal{N},\mathcal{F})\) is an \(s\)-TTF triple: \(\mathcal{N}\) is extension closed and Reminder~\ref{rem:weak} gives the vanishing of \(\mathbb{E}^{-1}\) and the inflation and deflation conditions. The two \(s\)-torsion pairs \((\mathcal{T},\mathcal{N})\) and \((\mathcal{N},\mathcal{F})\) therefore give functorial conflations
\begin{equation}\label{eq:trunc}
 tX\xrightarrow{a_X}X\longrightarrow i_*i^*X,\qquad
 i_*i^!X\longrightarrow X\xrightarrow{b_X}lX,
\end{equation}
with the unit \(X\to i_*i^*X\) and counit \(i_*i^!X\to X\), where \(t:\mathcal{B}\to\mathcal{T}\) is right adjoint to the inclusion and \(l:\mathcal{B}\to\mathcal{F}\) is left adjoint to the inclusion \cite[Remark 2.11]{MSV}. Hom adjunction and Lemma~\ref{lem:extadj} give
\[
 \operatorname{Hom}(\mathcal{T},\mathcal{N})=\operatorname{Hom}(\mathcal{N},\mathcal{F})=0,\qquad
 \mathbb{E}(\mathcal{T},\mathcal{N})=\mathbb{E}(\mathcal{N},\mathcal{F})=0.
\]
Applying \(\operatorname{Hom}(T,-)\) (\(T\in\mathcal{T}\)) to the second conflation in \eqref{eq:trunc}, and \(\operatorname{Hom}(-,F)\) (\(F\in\mathcal{F}\)) to the first, yields natural isomorphisms \(\operatorname{Hom}(T,X)\cong\operatorname{Hom}(T,lX)\) and \(\operatorname{Hom}(X,F)\cong\operatorname{Hom}(tX,F)\). By Yoneda's lemma and the inclusion adjunctions, \(t(b_X):tX\to tlX\) and \(l(a_X):ltX\to lX\) are natural isomorphisms, so \(l|_{\mathcal{T}}\) and \(t|_{\mathcal{F}}\) are mutually inverse additive equivalences. Since \(j^*\) annihilates \(\mathcal{N}\), both \(j^*a_X\) and \(j^*b_X\) are isomorphisms, which identifies \(j^*|_{\mathcal{T}}\) and \(j^*|_{\mathcal{F}}\) under these equivalences. Thus (3) and (4) are equivalent.

By the adjunction identities, \(\operatorname{Im} j_!\subseteq\mathcal{T}\) and \(\operatorname{Im} j_*\subseteq\mathcal{F}\). Under (3), for any \(T\in\mathcal{T}\) the counit \(j_!j^*T\to T\) is a morphism in \(\mathcal{T}\) sent to an isomorphism by \(j^*\), hence is invertible; dually, (4) gives \(\operatorname{Im} j_*=\mathcal{F}\). Conversely, under (2), full faithfulness of \(j_!\) and \(j_*\) implies that \(j^*|_{\mathcal{T}}\) and \(j^*|_{\mathcal{F}}\) are equivalences and therefore reflect isomorphisms.

Under (2), \(tX\to X\) and \(j_!j^*X\to X\) represent the same functor on \(\mathcal{T}=\operatorname{Im} j_!\), so they are related by an isomorphism commuting with the morphisms to \(X\). The first conflation in \eqref{eq:trunc} therefore yields the first conflation in \eqref{eq:standard}, and the second is dual. Conversely, setting \(i^*X=0\) or \(i^!X=0\) in \eqref{eq:standard} yields (2).
\end{proof}

\begin{remark}\label{rem:exact-split}
If \(\mathcal{B}\) is an exact category and the \(s\)-recollement is normalized, then it splits: applying \(i_*i^!\) to the first conflation of \eqref{eq:standard} at \(X=j_*C\) gives a short exact sequence with zero middle term, forcing \(i^*j_*C=0\), \(i^!j_!C=0\), and \(j_!C\cong j_*C\). Adjunction and \eqref{eq:extadj} then imply that all Hom and extension groups between \(\operatorname{Im} i_*\) and \(\operatorname{Im} j_!\) vanish, so \eqref{eq:standard} splits for every \(X\), and \((A,C)\mapsto i_*A\oplus j_!C\) defines an extriangulated equivalence \(\mathcal{A}\times\mathcal{C}\xrightarrow{\sim}\mathcal{B}\). Consequently, non-split normalized \(s\)-recollements only occur in non-exact extriangulated categories (such as the extension-closed subcategories of derived categories used in Sections~\ref{sec:cotorsion}--\ref{sec:twins}), whereas Example~\ref{ex:weak} shows that non-normalized exact \(s\)-recollements need not split.
\end{remark}

\section{Gluing and reconstructing cotorsion pairs}\label{sec:cotorsion}

\subsection{Gluing and Krull--Schmidt reconstruction}\label{subsec:gluing}
In a normalized \(s\)-recollement, the two standard conflations \eqref{eq:standard} together with the extension adjunction \eqref{eq:extadj} suffice to glue complete cotorsion pairs on \(\mathcal{A}\) and \(\mathcal{C}\).

\begin{theorem}\label{thm:glue}
    For a normalized \(s\)-recollement and complete cotorsion pairs \((\mathcal{U}_{\mathcal{A}},\mathcal{V}_{\mathcal{A}})\) on \(\mathcal{A}\) and \((\mathcal{U}_{\mathcal{C}},\mathcal{V}_{\mathcal{C}})\) on \(\mathcal{C}\), the glued classes \(\mathcal{U}_{\mathcal{B}}\) and \(\mathcal{V}_{\mathcal{B}}\) of Section~\ref{sec:introduction} form a complete cotorsion pair in \(\mathcal{B}\). Moreover, \(i^*\mathcal{U}_{\mathcal{B}}=\mathcal{U}_{\mathcal{A}}\), \(i^!\mathcal{V}_{\mathcal{B}}=\mathcal{V}_{\mathcal{A}}\), \(j^*\mathcal{U}_{\mathcal{B}}=\mathcal{U}_{\mathcal{C}}\), and \(j^*\mathcal{V}_{\mathcal{B}}=\mathcal{V}_{\mathcal{C}}\).
\end{theorem}
\begin{proof}
    Since the functors are additive and extriangulated, \(\mathcal{U}_{\mathcal{B}}\) and \(\mathcal{V}_{\mathcal{B}}\) are closed under direct summands and extensions. For \(X\in\mathcal{U}_{\mathcal{B}}\) and \(Y\in\mathcal{V}_{\mathcal{B}}\), applying the Hom--extension sequence to the first conflation in \eqref{eq:standard} yields an exact sequence whose outer extension groups vanish by \eqref{eq:extadj}:
    \[
        \mathbb{E}_{\mathcal{B}}(i_*i^*X,Y)\cong\mathbb{E}_{\mathcal{A}}(i^*X,i^!Y)=0,\qquad
        \mathbb{E}_{\mathcal{B}}(j_!j^*X,Y)\cong\mathbb{E}_{\mathcal{C}}(j^*X,j^*Y)=0.
    \]
    Hence \(\mathbb{E}_{\mathcal{B}}(X,Y)=0\).

    To approximate \(X\in\mathcal{B}\), we choose a right cotorsion conflation \(V_C\to U_C\to j^*X\); applying \(j_*\) and realizing the induced extension along the unit \(X\to j_*j^*X\), we obtain the first commutative diagram of conflations below (with top row \(j_*V_C\to M\to X\)). Next, we choose a right cotorsion conflation \(V_A\to U_A\to i^*M\), apply \(i_*\), and realize the induced extension along the unit \(M\to i_*i^*M\) to obtain the second diagram:

    \begin{center}
        \begin{tikzcd}[column sep=small,row sep=small]
            j_*V_C \arrow[r] \arrow[d, equal] & M \arrow[r] \arrow[d] & X \arrow[d] \\
            j_*V_C \arrow[r] & j_*U_C \arrow[r] & j_*j^*X
        \end{tikzcd}
        \qquad
        \begin{tikzcd}[column sep=small,row sep=small]
            i_*V_A \arrow[r] \arrow[d, equal] & T \arrow[r] \arrow[d] & M \arrow[d] \\
            i_*V_A \arrow[r] & i_*U_A \arrow[r] & i_*i^*M
        \end{tikzcd}
    \end{center}
    Applying \(j^*\) to the first diagram makes both outer vertical arrows isomorphisms, so the middle vertical arrow is also an isomorphism by \cite[Corollary 3.6]{NP}, whence \(j^*M\cong U_C\). Likewise, applying \(i^*\) to the second diagram gives \(i^*T\cong U_A\), while applying \(j^*\) gives \(j^*T\cong j^*M\cong U_C\), so \(T\in\mathcal{U}_{\mathcal{B}}\). By \((\mathrm{ET4})^{\mathrm{op}}\), the two consecutive deflations \(T\to M\) and \(M\to X\) fit into a commutative diagram of conflations

    \begin{center}
        \begin{tikzcd}
            i_*V_A \arrow[r] \arrow[d, equal] & F \arrow[r] \arrow[d] & j_*V_C \arrow[d] \\
            i_*V_A \arrow[r] & T \arrow[r] \arrow[d] & M \arrow[d] \\
            & X \arrow[r, equal] & X
        \end{tikzcd}
    \end{center}
    Applying \(i^!\) and \(j^*\) to the top row gives \(i^!F\cong V_A\) and \(j^*F\cong V_C\), so \(F\in\mathcal{V}_{\mathcal{B}}\).

    Dually, choosing \(j^*X\to V_C'\to U_C'\), applying \(j_!\), and realizing the induced extension along \(j_!j^*X\to X\) gives \(X\to M'\to j_!U_C'\) with \(j^*M'\cong V_C'\). Choosing \(i^!M'\to V_A'\to U_A'\), applying \(i_*\), and realizing the induced extension along \(i_*i^!M'\to M'\) gives \(M'\to F'\to i_*U_A'\) with \(i^!F'\cong V_A'\) and \(j^*F'\cong V_C'\), so \(F'\in\mathcal{V}_{\mathcal{B}}\). By (ET4), the composite inflation yields conflations \(X\to F'\to T'\) and \(j_!U_C'\to T'\to i_*U_A'\), and applying \(i^*\) and \(j^*\) to \(j_!U_C'\to T'\to i_*U_A'\) shows that \(T'\in\mathcal{U}_{\mathcal{B}}\).

    Finally, the inclusions \(i_*\mathcal{U}_{\mathcal{A}},j_!\mathcal{U}_{\mathcal{C}}\subseteq\mathcal{U}_{\mathcal{B}}\) and \(i_*\mathcal{V}_{\mathcal{A}},j_*\mathcal{V}_{\mathcal{C}}\subseteq\mathcal{V}_{\mathcal{B}}\), together with the adjunction identities, yield the four equalities.
\end{proof}

\begin{remark}\label{rem:wwz-lz}
    The approximation step in Theorem~\ref{thm:glue} uses only the extriangulated functors and their adjunctions (cf.\ \cite[Lemma 4.5]{WWZ}). In a normalized \(s\)-recollement, \eqref{eq:standard} and \eqref{eq:extadj} yield orthogonality without assuming enough projectives, whereas the gluing theorem \cite[Theorem 4.4(1)]{WWZ} assumes enough projectives (or injectives) together with exactness in the sense of \cite[Definition 2.13]{WWZ}.
\end{remark}

We now turn to the converse direction: given a complete cotorsion pair \((\mathcal{U},\mathcal{V})\) in \(\mathcal{B}\), when do its induced pairs on \(\mathcal{A}\) and \(\mathcal{C}\) recover \((\mathcal{U},\mathcal{V})\) by gluing? The first part of the next theorem states what holds without assuming that \(\mathcal{A}\) is Krull--Schmidt; the second adds the Krull--Schmidt assumption to obtain completeness of \((i^*\mathcal{U},i^!\mathcal{V})\).

\begin{theorem}\label{thm:reconstruct}
    Let the \(s\)-recollement be normalized, and let \((\mathcal{U},\mathcal{V})\) be a complete cotorsion pair in \(\mathcal{B}\). Consider the two closure conditions
    \begin{equation}\label{eq:closures}
        i_*i^*\mathcal{U}\subseteq\mathcal{U},\qquad j_*j^*\mathcal{V}\subseteq\mathcal{V}.
    \end{equation}
    \begin{enumerate}
        \item If \((\mathcal{U},\mathcal{V})\) satisfies \eqref{eq:closures}, then \((j^*\mathcal{U},j^*\mathcal{V})\) is a complete cotorsion pair in \(\mathcal{C}\), \((i^*\mathcal{U},i^!\mathcal{V})\) is a cotorsion pair in \(\mathcal{A}\), and \((\mathcal{U},\mathcal{V})\) is recovered as the inverse image of \((i^*\mathcal{U},i^!\mathcal{V})\) and \((j^*\mathcal{U},j^*\mathcal{V})\). Conversely, if \((\mathcal{U},\mathcal{V})\) is glued from complete cotorsion pairs on \(\mathcal{A}\) and \(\mathcal{C}\), then \eqref{eq:closures} holds.
        \item If moreover \(\mathcal{A}\) is Krull--Schmidt, then \eqref{eq:closures} holds if and only if \((i^*\mathcal{U},i^!\mathcal{V})\) and \((j^*\mathcal{U},j^*\mathcal{V})\) are complete cotorsion pairs on \(\mathcal{A}\) and \(\mathcal{C}\), respectively, from which \((\mathcal{U},\mathcal{V})\) is obtained by gluing.
    \end{enumerate}
\end{theorem}
\begin{proof}
    We first prove~(1). If \((\mathcal{U},\mathcal{V})\) is glued from complete cotorsion pairs on \(\mathcal{A}\) and \(\mathcal{C}\), \eqref{eq:closures} follows from the adjunction identities. Conversely, assume \eqref{eq:closures}. Using the orthogonal characterizations of \(\mathcal{U},\mathcal{V}\) and \eqref{eq:extadj}, we have
    \[
        i_*i^*\mathcal{U}\subseteq\mathcal{U}\ \Longleftrightarrow\
        \mathbb{E}_{\mathcal{A}}(i^*\mathcal{U},i^!\mathcal{V})=0\ \Longleftrightarrow\
        i_*i^!\mathcal{V}\subseteq\mathcal{V},
    \]
    and likewise \(j_*j^*\mathcal{V}\subseteq\mathcal{V}\) is equivalent to \(j_!j^*\mathcal{U}\subseteq\mathcal{U}\). Setting \(\mathcal{U}_{\mathcal{A}}=i^*\mathcal{U}\) and \(\mathcal{V}_{\mathcal{A}}=i^!\mathcal{V}\), these four inclusions give
    \[
        \mathcal{U}_{\mathcal{A}}=\{A\in\mathcal{A}:i_*A\in\mathcal{U}\},\qquad
        \mathcal{V}_{\mathcal{A}}=\{A\in\mathcal{A}:i_*A\in\mathcal{V}\}.
    \]
    By \eqref{eq:extadj}, \(\mathbb{E}_{\mathcal{A}}(A,\mathcal{V}_{\mathcal{A}})=0\) is equivalent to \(\mathbb{E}_{\mathcal{B}}(i_*A,\mathcal{V})=0\), hence to \(A\in\mathcal{U}_{\mathcal{A}}\); dually, \(\mathcal{V}_{\mathcal{A}}=\mathcal{U}_{\mathcal{A}}^{\perp_{\mathbb{E}}}\). In particular, \(\mathcal{U}_{\mathcal{A}}\) and \(\mathcal{V}_{\mathcal{A}}\) are closed under direct summands and extensions. In \(\mathcal{C}\), setting \(\mathcal{U}_{\mathcal{C}}=j^*\mathcal{U}\) and \(\mathcal{V}_{\mathcal{C}}=j^*\mathcal{V}\), the same inclusions give \(\mathcal{U}_{\mathcal{C}}=\{C\in\mathcal{C}:j_!C\in\mathcal{U}\}\) and \(\mathcal{V}_{\mathcal{C}}=\{C\in\mathcal{C}:j_*C\in\mathcal{V}\}\), so both classes are closed under direct summands. Orthogonality follows from \(\mathbb{E}_{\mathcal{C}}(j^*\mathcal{U},j^*\mathcal{V})\cong\mathbb{E}_{\mathcal{B}}(j_!j^*\mathcal{U},\mathcal{V})=0\), and applying \(j^*\) to the two cotorsion conflations of \(j_!C\) proves completeness of \((\mathcal{U}_{\mathcal{C}},\mathcal{V}_{\mathcal{C}})\). Finally, each of \(\mathcal{U},\mathcal{V}\) is contained in the corresponding inverse image by definition; conversely, if \(i^*X\in\mathcal{U}_{\mathcal{A}}\) and \(j^*X\in\mathcal{U}_{\mathcal{C}}\), then \(i_*i^*X\in\mathcal{U}\) and \(j_!j^*X\in\mathcal{U}\) by the inclusions above, so the first conflation of \eqref{eq:standard} forces \(X\in\mathcal{U}\), and dually the second conflation recovers \(\mathcal{V}\). This establishes~(1).

    For~(2), suppose in addition that \(\mathcal{A}\) is Krull--Schmidt and \eqref{eq:closures} holds; by~(1), it remains only to prove completeness of \((\mathcal{U}_{\mathcal{A}},\mathcal{V}_{\mathcal{A}})\). For \(A\in\mathcal{A}\), applying \(i^*\) to a right cotorsion conflation of \(i_*A\) yields a deflation \(q:i^*U\to A\) that is a right \(\mathcal{U}_{\mathcal{A}}\)-approximation: any morphism \(A'\to A\) with \(A'\in\mathcal{U}_{\mathcal{A}}\) lifts after applying \(i_*\) through the right \(\mathcal{U}\)-approximation in \(\mathcal{B}\), and applying \(i^*\) gives the desired factorization. Dually, applying \(i^!\) to a left cotorsion conflation of \(i_*A\) yields an inflation that is a left \(\mathcal{V}_{\mathcal{A}}\)-approximation.

    To apply the Wakamatsu lemma (Reminder~\ref{rem:heart}), we reduce \(q\) to a right minimal deflation. Since \(\mathcal{A}\) is Krull--Schmidt, every object has a semiperfect endomorphism ring. Removing from the domain of a right approximation \(q:U\to A\) any nonzero direct summand on which \(q\) vanishes preserves the approximation property (as \(q\) factors through the projection onto the complement) and strictly decreases the finite number of indecomposable summands counted with multiplicity. We claim that the resulting restriction \(q_0:U_0\to A\) is right minimal. Indeed, let \(R=\operatorname{End}(U_0)\) and let \(L=\{r\in R:q_0r=0\}\), which is a right ideal of \(R\). If \(L\) is not contained in the Jacobson radical \(J(R)\), semisimplicity of \(R/J(R)\) produces \(x\in L\) and \(y\in R\) such that \(\overline{xy}\) is a nonzero idempotent. Lifting this idempotent to \(e\in R\), we see that \(exye\) is invertible in \(eRe\), say with inverse \(u\). Then \(e'=xyeu\) is a nonzero idempotent in \(L\), since \(ee'=e\) and \(e'e=e'\) imply \(e'^2=e'\). Splitting \(e'\) removes a nonzero summand on which \(q_0\) vanishes, contradicting the choice of \(U_0\). Thus \(L\subseteq J(R)\), so every \(h\in R\) satisfying \(q_0h=q_0\) belongs to \(1+J(R)\) and is invertible. This proves right minimality, and the left version is dual.

    Since \(\mathcal{A}\) is Krull--Schmidt, it is idempotent complete and hence satisfies (WIC) \cite[Proposition 2.7]{Klapproth}. Writing \(q=q_0\pi\), (WIC) implies that \(q_0\) is a deflation. Completing \(q_0\) to a conflation \(K\to U_0\to A\), the extriangulated Wakamatsu lemma gives \(\mathbb{E}_{\mathcal{A}}(\mathcal{U}_{\mathcal{A}},K)=0\), so \(K\in\mathcal{V}_{\mathcal{A}}\). The dual argument provides the left cotorsion conflation, establishing~(2).
\end{proof}

\begin{remark}\label{rem:mz25}
    Ma and Zhou establish the corresponding closure equivalences for \(n\)-cotorsion pairs under (WIC) and with enough projectives and injectives \cite[Lemma 3.14]{MZ25}; at \(n=1\), their reconstruction uses three closure conditions \cite[Theorem 3.15 and Corollary 3.17]{MZ25}. In our normalized \(s\)-recollement setting, the Krull--Schmidt assumption on \(\mathcal{A}\) yields Theorem~\ref{thm:reconstruct} with only the two closure conditions in \eqref{eq:closures}.
\end{remark}

To show that neither closure condition in \eqref{eq:closures} can be omitted, we introduce a family of normalized \(s\)-recollements restricted from type \(A_2\) (which will also be used in Section~\ref{sec:hearts}). Let \(Q:1\to2\) over a field \(k\); its three indecomposable representations are the simple projective \(S_2=(0\to k)\), the projective \(P_1=(k\xrightarrow{1}k)\), and the simple injective \(S_1=(k\to 0)\), and we view \(k\in D^b(\operatorname{vect}_k)\) as concentrated in degree \(0\). The standard derived recollement of \(D^b(\operatorname{rep}_k Q)\) by two copies of \(D^b(\operatorname{vect}_k)\), with left embedding at vertex 2 and restriction at vertex 1, has the table
\[
    \begin{array}{c|ccc}
        X    & S_2[t] & P_1[t] & S_1[t] \\ \hline
        i^*X & k[t]   & 0      & k[t+1] \\
        i^!X & k[t]   & k[t]   & 0      \\
        j^*X & 0      & k[t]   & k[t]
    \end{array}
    \qquad
    i_*k[t]=S_2[t],\quad j_!k[t]=P_1[t],\quad j_*k[t]=S_1[t] .
\]
For example, \(i^*S_1[t]=k[t+1]\) follows by applying \(i^*\) to the triangle \(S_2[t]\to P_1[t]\to S_1[t]\to S_2[t+1]\) induced by \(0\to S_2\to P_1\to S_1\to0\).

For \(m\ge0\), we restrict the two copies of \(D^b(\operatorname{vect}_k)\) to \(\mathcal{A}_m=\operatorname{add}\{k[0],\dots,k[m+1]\}\) and \(\mathcal{C}_m=\operatorname{add}\{k[0],\dots,k[m]\}\) (where \(\operatorname{add}\) denotes the closure under finite direct sums and direct summands), and let \(\mathcal{B}_m\) be their common inverse image under \(i^*,i^!,j^*\). Since \(kQ\) is hereditary, the table gives
\begin{equation}\label{eq:B_m}
    \mathcal{B}_m=\operatorname{add}\{S_2[0],\dots,S_2[m+1],P_1[0],\dots,P_1[m],S_1[0],\dots,S_1[m]\}.
\end{equation}
For instance, the full subquiver of the Auslander--Reiten quiver of \(D^b(\operatorname{rep}_k Q)\) on the indecomposable objects of \(\mathcal{B}_2\) (with dashed arrows indicating the Auslander--Reiten translation \(\tau\)) is
\[
{\small
\begin{tikzcd}[column sep=0.5em,row sep=small]
 & P_1[0] \arrow[dr] & & S_2[1] \arrow[ll, dashed] \arrow[dr] & & S_1[1] \arrow[ll, dashed] \arrow[dr] & & P_1[2] \arrow[ll, dashed] \arrow[dr] & & S_2[3] \arrow[ll, dashed] \\
 S_2[0] \arrow[ur] & & S_1[0] \arrow[ll, dashed] \arrow[ur] & & P_1[1] \arrow[ll, dashed] \arrow[ur] & & S_2[2] \arrow[ll, dashed] \arrow[ur] & & S_1[2] \arrow[ll, dashed] \arrow[ur] &
\end{tikzcd}
}
\]
where each mesh corresponds to an Auslander--Reiten triangle and the general subcategory \(\mathcal{B}_m\) is the truncation ending at \(S_2[m+1]\). All six functors and both standard triangles restrict to these extension-closed subcategories, with \(\mathbb{E}^{-1}\) inherited from \(\operatorname{Hom}(-,-[-1])\), yielding normalized \(s\)-recollements. For \(m=0\) (four indecomposable objects), \(\mathcal{B}_0\) is neither exact (since \(S_2[0]\to0\to S_2[1]\) is a conflation) nor triangulated (since \(S_2[2]\notin\mathcal{B}_0\)), and the recollement does not split (since \(i^!j_!k[0]=k[0]\ne0\)).

For \(m=1\), \(\mathcal{B}_1\) has seven indecomposable objects. Between distinct indecomposable representations \(S_2,P_1,S_1\), the only nonzero Hom spaces are \(S_2\to P_1\) and \(P_1\to S_1\) (one-dimensional with zero composite), and the only nonzero \(\operatorname{Ext}^1\) is \(\operatorname{Ext}^1(S_1,S_2)=k\), so \(\mathbb{E}(X[t],Y[r])=\operatorname{Ext}^{r+1-t}(X,Y)\). Approximations of objects already in the relevant class are split conflations, and approximations of arbitrary objects follow by taking direct sums.

\begin{example}[\(i_*i^*\mathcal{U}\subseteq\mathcal{U}\) fails]\label{ex:left}
    In \(\mathcal{B}_1\), we take \(\mathcal{U}=\operatorname{add}\{S_2[0],S_2[2],P_1[0],S_1[0]\}\) and \(\mathcal{V}=\operatorname{add}\{S_2[2],P_1[0],S_1[0],S_1[1]\}\). Direct inspection gives \(\mathbb{E}(\mathcal{U},\mathcal{V})=0\). For \(S_2[1],P_1[1],S_1[1]\notin\mathcal{U}\), right cotorsion conflations are given respectively by
    \[
        P_1[0]\to S_1[0]\to S_2[1],\qquad P_1[0]\to0\to P_1[1],\qquad S_1[0]\to0\to S_1[1],
    \]
    and for \(S_2[0],S_2[1],P_1[1]\notin\mathcal{V}\), left cotorsion conflations are given by
    \[
        S_2[0]\to P_1[0]\to S_1[0],\qquad S_2[1]\to0\to S_2[2],\qquad P_1[1]\to S_1[1]\to S_2[2].
    \]
    Hence \((\mathcal{U},\mathcal{V})\) is complete. We have \(j_*j^*\mathcal{V}\subseteq\mathcal{V}\), while \(i_*i^*S_1[0]=S_2[1]\notin\mathcal{U}\). The induced classes in \(\mathcal{A}\) are \(\operatorname{add}\{k[0],k[1],k[2]\}\) and \(\operatorname{add}\{k[0],k[2]\}\), which fail to be orthogonal since \(\mathbb{E}(k[1],k[0])=k\).
\end{example}

\begin{example}[\(j_*j^*\mathcal{V}\subseteq\mathcal{V}\) fails]\label{ex:right}
    In \(\mathcal{B}_1\), we take \(\mathcal{U}=\mathcal{V}=\operatorname{add}\{S_2[0],\allowbreak S_2[2],\allowbreak P_1[0],\allowbreak S_1[1]\}\). Orthogonality is immediate, and for \(S_2[1],S_1[0],P_1[1]\) we have right cotorsion conflations
    \[
        S_2[0]\to0\to S_2[1],\qquad S_2[0]\to P_1[0]\to S_1[0],\qquad P_1[0]\to0\to P_1[1]
    \]
    and left cotorsion conflations
    \[
        S_2[1]\to0\to S_2[2],\qquad S_1[0]\to0\to S_1[1],\qquad P_1[1]\to S_1[1]\to S_2[2].
    \]
    Thus \((\mathcal{U},\mathcal{V})\) is complete and satisfies \(i_*i^*\mathcal{U}\subseteq\mathcal{U}\), while \(j_*j^*P_1[0]=S_1[0]\notin\mathcal{V}\). Both induced classes in \(\mathcal{C}\) equal \(\mathcal{C}_1\), which fails to be orthogonal since \(\mathbb{E}(k[1],k[0])=k\).
\end{example}

\subsection{Special approximations in \texorpdfstring{\(\mathcal{A}\)}{A}}\label{subsec:special}
We now examine where the Krull--Schmidt hypothesis entered the proof of Theorem~\ref{thm:reconstruct}. Starting with a complete cotorsion pair \((\mathcal{U},\mathcal{V})\) in \(\mathcal{B}\) satisfying \eqref{eq:closures}, we know without the Krull--Schmidt assumption that \((j^*\mathcal{U},j^*\mathcal{V})\) is complete, that \(\mathcal{U}\) and \(\mathcal{V}\) are recovered as the inverse images of the induced classes in \(\mathcal{A}\) and \(\mathcal{C}\), and that \((\mathcal{U}_{\mathcal{A}},\mathcal{V}_{\mathcal{A}})=(i^*\mathcal{U},i^!\mathcal{V})\) is a cotorsion pair in \(\mathcal{A}\). It remains to construct special approximations in \(\mathcal{A}\). As we show below, \((\mathcal{U},\mathcal{V})\) always yields a special right approximation of the direct sum \(A\oplus i^*j_*W\) with \(W\in\mathcal{W}_{\mathcal{C}}=j^*\mathcal{U}\cap j^*\mathcal{V}\), so the question reduces to splitting off the summand \(A\).

We use Nicholson's exchange criterion \cite[Proposition 1.1(4) and Theorem 2.1]{Nicholson}: a ring \(R\) is an \emph{exchange ring} if for every \(f\in R\) there is an idempotent \(u\in fR\) with \(1-u\in(1-f)R\). Multiplication in an endomorphism ring is composition.

\begin{lemma}\label{lem:exchange}
    In an idempotent-complete extriangulated category, let \(\mathcal L,\mathcal R\) be additive classes closed under direct summands with \(\mathbb{E}(\mathcal L,\mathcal R)=0\). Suppose \(K\to D\xrightarrow{q}A\oplus Q\) is a conflation with \(D\in\mathcal L\) and \(K\in\mathcal R\). If \(\operatorname{End}(D)\) is an exchange ring, then there exist conflations \(K_1\to D_1\to A\) and \(K_0\to D_0\to Q\) with \(D_1,D_0\in\mathcal L\) and \(K_1,K_0\in\mathcal R\).
\end{lemma}
\begin{proof}
    Let \(e\) be the idempotent on \(A\oplus Q\) with image \(A\). Since \(\mathbb{E}(D,K)=0\), exactness of \(\operatorname{Hom}(D,-)\) lifts \(eq\) to \(f\in\operatorname{End}(D)\) satisfying \(qf=eq\). By the exchange property, there is an idempotent \(u\in\operatorname{End}(D)\) with \(u=fc\) and \(1-u=(1-f)d\). Then \((1-e)qu=0\) and \(eq(1-u)=0\), so \(qu=eq\).

    Splitting \(u\) and \(1-u\) decomposes \(q\) as \(q_1\oplus q_0:D_1\oplus D_0\to A\oplus Q\). Composing \(q\) with the projections onto \(A\) and \(Q\) yields deflations factoring through \(q_1\) and \(q_0\); since idempotent completeness implies (WIC) \cite[Proposition 2.7]{Klapproth}, each \(q_i\) is a deflation. Completing them to conflations with first terms \(K_i\), their direct sum shares the deflation \(q\) with the original conflation, so \((\mathrm{ET3})^{\mathrm{op}}\) and \cite[Corollary 3.6]{NP} give \(K_1\oplus K_0\simeq K\). Since \(\mathcal L\) and \(\mathcal R\) are closed under direct summands, we obtain \(D_i\in\mathcal L\) and \(K_i\in\mathcal R\).
\end{proof}

\begin{theorem}[Exchange in a chosen approximation]\label{thm:exchange}
    Let the \(s\)-recollement be normalized, \((\mathcal{U},\mathcal{V})\) a complete cotorsion pair in \(\mathcal{B}\) satisfying \eqref{eq:closures}, and \(\mathcal{A}\) idempotent complete. Suppose that for every \(A\in\mathcal{A}\) one can choose \(W\in\mathcal{W}_{\mathcal{C}}:=j^*\mathcal{U}\cap j^*\mathcal{V}\) and a conflation
    \begin{equation}\label{eq:enlarged}
        K\longrightarrow D\longrightarrow A\oplus i^*j_*W,\qquad
        K\in\mathcal{V}_{\mathcal{A}},\quad D\in\mathcal{U}_{\mathcal{A}},
    \end{equation}
    such that \(\operatorname{End}_{\mathcal{A}}(D)\) is an exchange ring. Then both induced pairs \((i^*\mathcal{U},i^!\mathcal{V})\) and \((j^*\mathcal{U},j^*\mathcal{V})\) are complete and recover \((\mathcal{U},\mathcal{V})\) by gluing. In particular, if every object of \(i^*\mathcal{U}\) has an exchange endomorphism ring, then the equivalence of Theorem~\ref{thm:reconstruct} holds with idempotent completeness of \(\mathcal{A}\) in place of Krull--Schmidt.
\end{theorem}
\begin{proof}
    To see that a conflation of the form \eqref{eq:enlarged} always exists, take a right cotorsion conflation \(V\to U\to i_*A\) in \(\mathcal{B}\). Applying \(j^*\) identifies \(j^*V\simeq j^*U=W\in\mathcal{W}_{\mathcal{C}}\). Composing the inflation \(i_*i^!V\to V\) with \(V\to U\) and applying (ET4) yields a commutative diagram of conflations

    \begin{center}
        \begin{tikzcd}
            i_*i^!V \arrow[r] \arrow[d, equal] & V \arrow[r] \arrow[d] & j_*W \arrow[d] \\
            i_*i^!V \arrow[r] & U \arrow[r] \arrow[d] & Y \arrow[d] \\
            & i_*A \arrow[r, equal] & i_*A
        \end{tikzcd}
    \end{center}
    The right-hand column splits because \(\mathbb{E}_{\mathcal{B}}(i_*A,j_*W)\cong\mathbb{E}_{\mathcal{C}}(0,W)=0\), so applying \(i^*\) to the middle row produces \eqref{eq:enlarged} with \(D=i^*U\). This verifies the existence of \eqref{eq:enlarged} for the final assertion; under the hypothesis of the theorem, Lemma~\ref{lem:exchange} splits off a special right approximation of \(A\) from the chosen conflation \eqref{eq:enlarged}.

    These special right approximations suffice for completeness of \((\mathcal{U}_{\mathcal{A}},\mathcal{V}_{\mathcal{A}})\). Applying \(i^!\) to a left cotorsion conflation \(i_*A\to V'\to U'\) in \(\mathcal{B}\) gives \(A\to V_0\to Z\) with \(V_0\in\mathcal{V}_{\mathcal{A}}\). Taking a special right approximation \(K_Z\to D_Z\to Z\) and applying \cite[Proposition 3.15]{NP} over \(Z\) yields a commutative diagram of conflations
    \begin{center}
        \begin{tikzcd}
            & K_Z \arrow[r, equal] \arrow[d] & K_Z \arrow[d] \\
            A \arrow[r] \arrow[d, equal] & M \arrow[r] \arrow[d] & D_Z \arrow[d] \\
            A \arrow[r] & V_0 \arrow[r] & Z
        \end{tikzcd}
    \end{center}
    Since \(\mathcal{V}_{\mathcal{A}}\) is extension closed and \(K_Z,V_0\in\mathcal{V}_{\mathcal{A}}\), the middle column gives \(M\in\mathcal{V}_{\mathcal{A}}\), so the middle row is the required special left approximation. The remaining claims follow from Theorem~\ref{thm:reconstruct}(1).
\end{proof}

Theorem~\ref{thm:exchange} also applies to non-Krull--Schmidt categories. For example, take the countable product of the unrestricted derived recollement for \(1\to2\) from Subsection~\ref{subsec:gluing}, with triangles and adjunctions coordinatewise. Every endomorphism ring in \(\mathcal{A}\) is a product of endomorphism rings of finite-dimensional graded pieces. For any endomorphism \(f\) of a finite-dimensional vector space \(E\), choose a complement \(L\) to \(\operatorname{Im} f\cap\operatorname{Im}(1-f)\) inside \(\operatorname{Im}(1-f)\); since \(f+(1-f)=1\), we have \(E=\operatorname{Im} f\oplus L\) with \(L\subseteq\operatorname{Im}(1-f)\), and linear sections of \(f\) and \(1-f\) on their images factor the complementary projections through \(f\) and \(1-f\). Thus every endomorphism ring in \(\mathcal{A}\) is an exchange ring and idempotents split coordinatewise, yet the constant object \(k[0]\) has infinite support so \(\mathcal{A}\) is not Krull--Schmidt.

We now present two triangulated counterexamples showing that some splitting hypothesis is necessary, the second of which has all three categories idempotent complete.

\begin{example}[Even Euler characteristic]\label{ex:parity}
    Over any field \(k\), there exists a normalized triangulated recollement with a complete cotorsion pair in \(\mathcal{B}\) satisfying \eqref{eq:closures} in which an object of \(\mathcal{A}\) admits no special right approximation.
\end{example}
\begin{proof}
    In the derived recollement for \(1\to2\), write \(D=D^b(\operatorname{vect}_k)\). For an arrow \(x:E_1\to E_2\) of complexes, \(i^*x=\operatorname{Cone}(x)\), \(i^!x=E_2\), and \(j^*x=E_1\), while the three embeddings send \(L\) to \((0\to L)\), \((L\xrightarrow{1}L)\), and \((L\to0)\). Restrict both copies of \(D\) to \(D_{\mathrm{ev}}\), the objects of even Euler characteristic \(\chi(E)=\sum_{t\in\mathbb Z}(-1)^t\dim_k H^t(E)\), and let \(\mathcal{B}_{\mathrm{ev}}\) consist of arrows with even Euler characteristic at each vertex. Since Euler characteristic is additive on triangles and \(\chi(i^*x)=\chi(E_2)-\chi(E_1)\), all six functors and both standard triangles restrict to triangulated categories, with the two \(\mathbb{E}^{-1}\)-vanishing conditions in Reminder~\ref{rem:weak} inherited from shifted adjunction.

    On the two copies of \(D\), take \((\mathcal L,\mathcal R)\) with \(\mathcal L=\operatorname{add}\{k[t]:t\ge1\}\), \(\mathcal R=\operatorname{add}\{k[t]:t\le-1\}\) on the left and \((\mathcal M,\mathcal M)\) with \(\mathcal M=\operatorname{add}\{k[2t]:t\in\mathbb Z\}\) on the right. Theorem~\ref{thm:glue} gives a complete glued pair on the unrestricted middle category. With \(P_1,S_1\) as in Subsection~\ref{subsec:gluing}, the core of this glued pair contains \(P_1[-2]\) and \(S_1[0]\), whose images under \((i^*,i^!,j^*)\) are \((0,k[-2],k[-2])\) and \((k[1],0,k)\), with vertex parities \((1,1)\) and \((1,0)\) spanning \(\mathbb F_2^2\). For a right approximation \(V\to U\to X\) of \(X\in\mathcal{B}_{\mathrm{ev}}\), the parities of \(V\) and \(U\) agree; adding the split triangle \(W\xrightarrow{1}W\to0\) for an object \(W\) in the core of that parity ensures that both terms lie in \(\mathcal{B}_{\mathrm{ev}}\) (and \(0\to W\xrightarrow{1}W\) similarly gives left approximations). Thus the induced pair on \(\mathcal{B}_{\mathrm{ev}}\) is complete and satisfies \eqref{eq:closures}, with induced classes \(\mathcal L\cap D_{\mathrm{ev}}\) and \(\mathcal R\cap D_{\mathrm{ev}}\) in \(\mathcal{A}\).

    Take \(Z=k[1]\oplus k[0]\in D_{\mathrm{ev}}\). In any special right approximation triangle \(V\to U\to Z\), the morphism \(V\to U\) vanishes because the shift indices of \(V\) are \(\le-1\) and those of \(U\) are \(\ge1\), forcing \(Z\simeq U\oplus V[1]\). Since the shift indices of \(U\) are \(\ge1\) and those of \(V[1]\) are \(\le0\), we obtain \(U\simeq k[1]\), which has odd Euler characteristic.
\end{proof}

In Example~\ref{ex:parity}, the projection of \(Z\) onto \(k[1]\) fails to split in \(D_{\mathrm{ev}}\). As the next theorem shows, idempotent completeness alone does not ensure that \((i^*\mathcal{U},i^!\mathcal{V})\) is complete.

\begin{theorem}[Idempotent-complete counterexample]\label{thm:node}
    There exists a normalized recollement of essentially small idempotent-complete triangulated categories with a complete cotorsion pair \((\mathcal{U},\mathcal{V})\) in \(\mathcal{B}\) satisfying \eqref{eq:closures} such that \((j^*\mathcal{U},j^*\mathcal{V})\) is complete, \(\mathcal{U}\) and \(\mathcal{V}\) are recovered as the inverse images of the induced classes in \(\mathcal{A}\) and \(\mathcal{C}\), and \((i^*\mathcal{U},i^!\mathcal{V})\) is a cotorsion pair in \(\mathcal{A}\), yet some objects of \(\mathcal{A}\) admit neither a left nor a right special approximation.
\end{theorem}
\begin{proof}
    We start with the cotorsion pair \((\mathcal X,\mathcal Y)\) of He and Zhang \cite[(1.1)]{HZ} in the idempotent completion of the homotopy category of the nodal curve ring of Bondarko and Sosnilo \cite[\S3.1]{BS}:
    \[
        R=\mathbb Q[x,y]/(y^2-x^3-x^2),\qquad
        \mathcal{D}=K(\operatorname{proj}R),\qquad \mathcal{A}=\operatorname{Kar}(\mathcal{D}),
    \]
    where complexes are unbounded, cohomologically graded, with finitely generated projective terms in \(\mathcal{D}\), \(\operatorname{Kar}(\mathcal{D})\) denotes the idempotent completion of \(\mathcal{D}\), and \(\mathcal{D}\subsetneq\mathcal{A}\). Let \(\mathcal X,\mathcal Y\) be the isomorphism-closed classes of complexes in \(\mathcal{D}\) supported in degrees \(\ge0\) and \(\le0\), respectively. Each one-sided homotopy category is idempotent complete by Schn\"urer \cite[Theorem 3.1]{Schnurer} (see also \cite[Proposition 1.1.2(1)]{BS}), so both \(\mathcal X\) and \(\mathcal Y\) are closed under direct summands in \(\mathcal{A}\). By \cite[Lemma 2.1 and Theorem 2.2]{HZ}, \(\operatorname{Hom}(\mathcal X,\mathcal Y[1])=0\); brutal truncation at degree \(0\) of \(D\in\mathcal{D}\) gives special right and left approximation triangles in \(\mathcal{D}\), which show that \(\mathcal X={}^{\perp_{\mathbb{E}}}\mathcal Y\) and \(\mathcal Y=\mathcal X^{\perp_{\mathbb{E}}}\) in \(\mathcal{A}\), whereas any special approximation triangle for \(A\in\mathcal{A}\) has its other two terms in \(\mathcal{D}\) and thus forces \(A\in\mathcal{D}\).

    We realize \(\mathcal{A}\) inside the homotopy category \(K(\mathcal P)\) of countably generated projective \(R\)-modules \(\mathcal P\) \cite[\S3]{HZ}. For any \(A\in\mathcal{A}\), choosing \(D=A\oplus A'\in\mathcal{D}\) and taking the cone of \(0_A\oplus 1_{A'}:D\to D\) gives
    \begin{equation}\label{eq:double}
        A\oplus A[1]\in\mathcal{D}.
    \end{equation}
    We will construct a recollement in which the summand \(A[1]\) arises as \(i^*j_*W\) for some \(W\) in the core of the cotorsion pair on \(\mathcal{C}\).

    Choose a representative complex \(P_\lambda\) in \(K(\mathcal P)\) for each isomorphism class of \(\mathcal{A}\) (a set, since countably generated projective \(R\)-modules and their complexes have sets of representatives). Let \(\mathcal S\) be the semisimple category of finite-support families of finite-dimensional \(\mathbb Q\)-vector spaces indexed by these labels, and in \(\mathcal{C}=K^b(\mathcal S)\) let \(E\) consist of finite direct sums of even shifts of the simple stalk complexes concentrated in degree \(0\). Splitting complexes over \(\mathcal S\) shows that \(\mathcal{C}\) is idempotent complete and that \((E,E)\) is complete. Define a dg functor \(F\) from the dg category \(\mathcal C_{\mathrm{dg}}\) of bounded complexes over \(\mathcal S\) to the dg category of complexes over \(\mathcal P\) by
    \[
        FX=\bigoplus_\lambda\operatorname{Tot}(X_\lambda\otimes_{\mathbb Q}P_\lambda),\qquad
        d(x\otimes y)=d_Xx\otimes y+(-1)^{|x|}x\otimes d_{P_\lambda}y.
    \]
    Boundedness of \(X\) and finite support ensure that the direct sum in each degree is finite; homogeneous maps act by \(a\otimes1\), preserving shifts and cones, inducing a triangulated functor \(K^b(\mathcal S)\to\mathcal{A}\), and every \(A\in\mathcal{A}\) is isomorphic to \(FW\) for a stalk complex \(W\in E\).

    We realize \(F\) in a dg category \(\mathcal{B}_{\mathrm{dg}}\) whose objects are triples \(M=(X,Y,u)\) with \(X\in\mathcal C_{\mathrm{dg}}\), \(Y\) a complex over \(\mathcal P\) representing an object of \(\mathcal{A}\), and \(u:FX\hookrightarrow Y\) a chain map that is a split monomorphism in every degree. For two triples \(M=(X,Y,u)\) and \(M'=(X',Y',u')\), the graded Hom complex \(\operatorname{Hom}^\bullet(M,M')\) consists of pairs \((a,b)\) of homogeneous maps \(a:X\to X'\) and \(b:Y\to Y'\) of the same degree satisfying \(bu=u'Fa\), with componentwise differentials and compositions. For a closed degree-zero morphism \(g=(a,b):M\to M'\), the triple \(C_g=(\operatorname{Cone}(a),\operatorname{Cone}(b),\operatorname{diag}(u',u[1]))\) of componentwise cones has degreewise split chain inclusion and second component in \(\mathcal{A}\). For any triple \(T=(X_T,Y_T,w)\), writing \(C^\bullet(T,M)=\operatorname{Hom}^\bullet(T,M)\), a degree-\(n\) map \(T\to C_g\) consists of graded pairs \(h'=(x',y')\) and \(h=(x,y)\) of degrees \(n\) and \(n+1\) satisfying \(y'w=u'F(x')\), \(yw=uF(x)\), and \(\partial(h',h)=(\partial h'+gh,-\partial h)\). Hence \(C^\bullet(T,C_g)\) is naturally the cone of \(g\circ-\) and componentwise shift represents \(C^\bullet(T,M)[1]\), so \(\mathcal{B}=H^0(\mathcal{B}_{\mathrm{dg}})\) is triangulated by \cite[\S4.5]{Keller} and essentially small.

    Writing \(Q=Y/u(FX)\), we define
    \[
        \begin{array}{lll}
            i^*M=Q,       & i^!M=Y,        & j^*M=X,                                     \\
            i_*A=(0,A,0), & j_!X=(X,FX,1), & j_*X=(X,\operatorname{Cone}(1_{FX}),\iota),
        \end{array}
    \]
    where \(\iota\) includes \(FX\) into \(\operatorname{Cone}(1_{FX})\). The degreewise split sequence for \(u\) shows that \(Q\in\mathcal{A}\), and the first five functors preserve shifts and cones. Hom-complex identifications give \(i^*\dashv i_*\dashv i^!\) and \(j_!\dashv j^*\). For \(j^*\dashv j_*\), graded splitting of \(u\) yields a short exact sequence of complexes
    \[
        0\to\operatorname{Hom}^\bullet(Q,\operatorname{Cone}(1_{FX'}))\to\operatorname{Hom}^\bullet(M,j_*X')\to\operatorname{Hom}^\bullet(X,X')\to0
    \]
    with contractible kernel, giving an \(H^0\)-bijection natural in \(M\) (and in \(X'\), via the diagonal map on identity cones induced by a chain map \(a:X'\to X''\)). As a right adjoint of a triangulated functor, \(j_*\) is triangulated, and the adjunction identities give full faithfulness.

    The pairs \((j^*,i^!)\) and \((j^*,i^*)\) each jointly detect zero objects and hence isomorphisms, via the graded-split sequence \(0\to\operatorname{Hom}^\bullet(Q,Y)\to\operatorname{Hom}^\bullet(M,M)\to\operatorname{Hom}^\bullet(X,X)\to0\) and the triangle \(FX\to Y\to Q\). The cone of \((1,u):j_!X\to M\) maps to \(i_*Q\) via \(\operatorname{Cone}(u)\to Q\), an isomorphism under \(j^*,i^*\), while the cone of \(i_*Y\to M\) maps to \(j_*X\) via the morphism corresponding to \(1_X\) under \(j^*\dashv j_*\) (whose first component is \(1_X\)), which is an isomorphism under \(j^*,i^!\). Thus both standard triangles hold with their adjunction morphisms, \(\ker j^*=\operatorname{Im} i_*\), and shifted adjunction gives the two \(\mathbb{E}^{-1}\)-vanishing conditions in Reminder~\ref{rem:weak}.

    To verify idempotent completeness of \(\mathcal{B}\), extend the functors to its triangulated idempotent completion \(\operatorname{Kar}(\mathcal{B})\) \cite[Theorem 1.5]{BalSch}. If \(Z\in\operatorname{Kar}(\mathcal{B})\) has \(j^*Z=0\), choose \(Z\xrightarrow{s}M\xrightarrow{r}Z\) with \(M\in\mathcal{B}\) and \(rs=1_Z\). By adjunction \(r\) vanishes on \(j_!j^*M\), so \(r=t\eta_M\) for \(\eta_M:M\to i_*i^*M\), giving \(t(\eta_Ms)=1_Z\); splitting the idempotent \((\eta_Ms)t\) in \(\operatorname{Im} i_*\) (since \(\mathcal{A}\) is idempotent complete) shows that \(Z\in\operatorname{Im} i_*\subseteq\mathcal{B}\). For arbitrary \(N\in\operatorname{Kar}(\mathcal{B})\), completing the counit \(L=j_!j^*N\to N\) to \(L\to N\to Z\xrightarrow{\delta}L[1]\) gives \(j^*Z=0\), so both \(L\) and \(Z\) lie in \(\mathcal{B}\); by fullness \(\delta\) lies in \(\mathcal{B}\), and its shifted cone represents \(N\) in \(\mathcal{B}\).

    Finally, define \((\mathcal{U},\mathcal{V})\) as the inverse-image classes from \((\mathcal X,\mathcal Y)\) and \((E,E)\). They are closed under direct summands and extensions, and orthogonal by the first standard triangle. Given \(M\in\mathcal{B}\), choose a distinguished triangle \(V_C\to U_C\to j^*M\to V_C[1]\) with \(U_C,V_C\in E\), take the adjoint morphism \(M\to j_*V_C[1]\) along \(j^*\dashv j_*\), and complete it to a distinguished triangle \(j_*V_C\to N\to M\to j_*V_C[1]\), so that \(j^*N\simeq U_C\). Setting \(A=i^*N\), choosing \(W\in E\) with \(FW\simeq A\), and putting \(N'=N\oplus j_*W\), we have \(i^*j_*W\simeq FW[1]\) and hence \(i^*N'\in\mathcal{D}\) by \eqref{eq:double}. Taking a special right approximation triangle \(K\to P\to i^*N'\to K[1]\) in \(\mathcal{D}\), taking the adjoint morphism \(N'\to i_*K[1]\) along \(i^*\dashv i_*\), and completing it to a distinguished triangle yields \(i_*K\to T\to N'\to i_*K[1]\) with \(i^*T\simeq P\) and \(j^*T\simeq U_C\oplus W\), so \(T\in\mathcal{U}\). In the composite \(T\to N'\to N\to M\) (where \(N'\to N\) is the projection), the three steps sit in distinguished triangles with first terms \(i_*K,j_*W,j_*V_C\in\mathcal{V}\). Applying the octahedral axiom first to \(T\to N'\to N\) and then to \(T\to N\to M\) yields two commutative diagrams of distinguished triangles

    \begin{center}
        \begin{tikzcd}[column sep=small,row sep=small]
            i_*K \arrow[r] \arrow[d, equal] & V_1 \arrow[r] \arrow[d] & j_*W \arrow[d] \\
            i_*K \arrow[r] & T \arrow[r] \arrow[d] & N' \arrow[d] \\
            & N \arrow[r, equal] & N
        \end{tikzcd}
        \qquad
        \begin{tikzcd}[column sep=small,row sep=small]
            V_1 \arrow[r] \arrow[d, equal] & V \arrow[r] \arrow[d] & j_*V_C \arrow[d] \\
            V_1 \arrow[r] & T \arrow[r] \arrow[d] & N \arrow[d] \\
            & M \arrow[r, equal] & M
        \end{tikzcd}
    \end{center}
    The two top rows give \(V_1\in\mathcal{V}\) and \(V\in\mathcal{V}\) by extension closure, and the middle column of the second diagram yields the required distinguished triangle \(V\to T\to M\to V[1]\). Rotating a special right approximation triangle \(V'\to U'\to M[1]\to V'[1]\) yields the special left approximation triangle \(M\to V'\to U'\to M[1]\). The adjunction identities give \eqref{eq:closures} and recover \((\mathcal X,\mathcal Y)\) on \(\mathcal{A}\) and \((E,E)\) on \(\mathcal{C}\), so every object of \(\mathcal{A}\setminus\mathcal{D}\) lacks both special approximations.
\end{proof}

\begin{remark}\label{rem:lv-mz}
    Shifting \(\mathcal{V}\) in Theorem~\ref{thm:node} by \([1]\) gives a triangulated torsion pair \((\mathcal{U},\mathcal{V}[1])\) as defined in \cite[Definition 3.12]{LV}, satisfying both closure conditions \(j_!j^*\mathcal{U}\subseteq\mathcal{U}\) and \(j_*j^*(\mathcal{V}[1])\subseteq\mathcal{V}[1]\). The converse gluing statement \cite[Theorem 6.7(2)]{LV} would make \((\mathcal X,\mathcal Y[1])\) a torsion pair on \(\mathcal{A}\), forcing \(\mathcal{A}=\mathcal{D}\), a contradiction. In particular, \((\mathcal{U},\mathcal{V}[1])\) is a torsion pair but not a \(t\)-structure, since \(E\) is not closed under \([1]\). Moreover, choosing \(A_0\in\mathcal{A}\setminus\mathcal{D}\) and a stalk complex \(W\in E\) with \(FW\simeq A_0[-1]\) gives \(j_*W\in\mathcal{V}\) while \(i_*i^*j_*W\notin\mathcal{V}\), so the additional condition \(i_*i^*\mathcal{V}\subseteq\mathcal{V}\) in \cite[Corollaries 3.17(3) and 3.18(3)]{MZ25} also fails here.
\end{remark}

\section{Hearts of cotorsion pairs}\label{sec:hearts}

\subsection{Heart adjunctions and proof of Theorem~\ref{thm:main}}
To induce an adjunction on the hearts from \(F:\mathcal{D}\rightleftarrows\mathcal{D}':G\), we must control morphisms factoring through \(\mathcal{W}_{\mathcal{D}}\) and \(\mathcal{W}_{\mathcal{D}'}\). Although \(F\) may not map \(\mathcal{W}_{\mathcal{D}}\) into \(\mathcal{W}_{\mathcal{D}'}\), its composite with \(H_{\mathcal{D}'}\) still annihilates all morphisms factoring through \(\mathcal{W}_{\mathcal{D}}\) whenever \(F(\mathcal{U}_{\mathcal{D}})\subseteq\mathcal{U}_{\mathcal{D}'}\).

\begin{lemma}\label{lem:heartadj}
Let \(F:\mathcal{D}\rightleftarrows\mathcal{D}':G\) be an extriangulated adjunction between extriangulated categories equipped with complete cotorsion pairs. Suppose that
\[
 F(\mathcal{U}_{\mathcal{D}})\subseteq\mathcal{U}_{\mathcal{D}'},\qquad G(\mathcal{V}_{\mathcal{D}'})\subseteq\mathcal{V}_{\mathcal{D}}.
\]
Then \(H_{\mathcal{D}'}F\) and \(H_{\mathcal{D}} G\), restricted to preheart representatives, descend to additive functors \(\bar F:\mathcal{H}_{\mathcal{D}}\rightleftarrows\mathcal{H}_{\mathcal{D}'}:\bar G\) with \(\bar F\dashv\bar G\).
\end{lemma}
\begin{proof}
Since \(F(\mathcal{W}_{\mathcal{D}})\subseteq\mathcal{U}_{\mathcal{D}'}\) and \(H_{\mathcal{D}'}\) vanishes on \(\mathcal{U}_{\mathcal{D}'}\) (Reminder~\ref{rem:heart}), \(H_{\mathcal{D}'}F\) annihilates all morphisms factoring through \(\mathcal{W}_{\mathcal{D}}\). Dually, \(H_{\mathcal{D}} G\) annihilates the ideal \([\mathcal{W}_{\mathcal{D}'}]\), so both composites descend to the hearts.

We next show that \(F(\mathcal{D}^-)\subseteq(\mathcal{D}')^-\). For \(X\in\mathcal{D}^-\), choose a conflation \(X\to W\to U\) with \(W\in\mathcal{W}_{\mathcal{D}}\) and \(U\in\mathcal{U}_{\mathcal{D}}\); applying \(F\) yields \(FX\to FW\to FU\) with \(FW,FU\in\mathcal{U}_{\mathcal{D}'}\). Taking a left cotorsion conflation \(FW\to V'\to U'\), extension closure of \(\mathcal{U}_{\mathcal{D}'}\) implies \(V'\in\mathcal{W}_{\mathcal{D}'}\). Composing the two inflations by (ET4) produces a commutative diagram of conflations
\begin{center}
    \begin{tikzcd}
 FX \arrow[r] \arrow[d, equal] & FW \arrow[r] \arrow[d] & FU \arrow[d] \\
 FX \arrow[r] & V' \arrow[r] \arrow[d] & Z \arrow[d] \\
 & U' \arrow[r, equal] & U'
\end{tikzcd}
\end{center}
so \(Z\in\mathcal{U}_{\mathcal{D}'}\) and \(FX\in(\mathcal{D}')^-\). Dually, \(G((\mathcal{D}')^+)\subseteq\mathcal{D}^+\).

Let \(X\in\mathcal{D}^-\) and \(Y\in(\mathcal{D}')^+\). Any morphism \(X\to V\) with \(V\in\mathcal{V}_{\mathcal{D}}\) factors through some \(W\in\mathcal{W}_{\mathcal{D}}\) (apply the Hom--extension sequence to \(X\to W\to U\) and use \(\mathbb{E}(U,V)=0\)); dually, any morphism \(U'\to Y\) with \(U'\in\mathcal{U}_{\mathcal{D}'}\) factors through some \(W'\in\mathcal{W}_{\mathcal{D}'}\). If \(FX\to Y\) factors through \(\mathcal{W}_{\mathcal{D}'}\), its adjoint morphism factors through \(G(\mathcal{W}_{\mathcal{D}'})\subseteq\mathcal{V}_{\mathcal{D}}\) and hence through \(\mathcal{W}_{\mathcal{D}}\); conversely, if \(X\to GY\) factors through \(\mathcal{W}_{\mathcal{D}}\), its adjoint morphism factors through \(F(\mathcal{W}_{\mathcal{D}})\subseteq\mathcal{U}_{\mathcal{D}'}\) and hence through \(\mathcal{W}_{\mathcal{D}'}\). Thus the adjunction \(F\dashv G\) induces a natural bijection
\[
 \operatorname{Hom}_{\mathcal{D}'}(FX,Y)/[\mathcal{W}_{\mathcal{D}'}]\;\cong\;\operatorname{Hom}_{\mathcal{D}}(X,GY)/[\mathcal{W}_{\mathcal{D}}].
\]
For \(X\in P_{\mathcal{D}}\) and \(Y\in P_{\mathcal{D}'}\), combining this with the reflection of \(FX\in(\mathcal{D}')^-\) and the coreflection of \(GY\in\mathcal{D}^+\) from Reminder~\ref{rem:heart} yields natural bijections
\begin{align*}
 \operatorname{Hom}_{\mathcal{H}_{\mathcal{D}'}}(\bar F\bar X,\bar Y)
 &\cong \operatorname{Hom}_{\mathcal{D}'}(FX,Y)/[\mathcal{W}_{\mathcal{D}'}](FX,Y)\\
 &\cong \operatorname{Hom}_{\mathcal{D}}(X,GY)/[\mathcal{W}_{\mathcal{D}}](X,GY)\\
 &\cong \operatorname{Hom}_{\mathcal{H}_{\mathcal{D}}}(\bar X,\bar G\bar Y).
\end{align*}
Since \(H_{\mathcal{D}'}F\) vanishes on \([\mathcal{W}_{\mathcal{D}}]\) and \(H_{\mathcal{D}} G\) vanishes on \([\mathcal{W}_{\mathcal{D}'}]\), this bijection is natural in \(\bar X\in\mathcal{H}_{\mathcal{D}}\) and \(\bar Y\in\mathcal{H}_{\mathcal{D}'}\), giving \(\bar F\dashv\bar G\).
\end{proof}

A functor preserving both cotorsion classes commutes with the heart functors.

\begin{lemma}\label{lem:commute}
Let \(K:\mathcal{D}\to\mathcal{D}'\) be an extriangulated functor between extriangulated categories with complete cotorsion pairs \((\mathcal{U}_{\mathcal{D}},\mathcal{V}_{\mathcal{D}})\) and \((\mathcal{U}_{\mathcal{D}'},\mathcal{V}_{\mathcal{D}'})\). If \(K(\mathcal{U}_{\mathcal{D}})\subseteq\mathcal{U}_{\mathcal{D}'}\) and \(K(\mathcal{V}_{\mathcal{D}})\subseteq\mathcal{V}_{\mathcal{D}'}\), then its induced heart functor \(\bar K\) is its direct restriction to prehearts, and there is a natural isomorphism \(H_{\mathcal{D}'}K\cong\bar K H_{\mathcal{D}}\).
\end{lemma}
\begin{proof}
Applying \(K\) to the defining conflations shows that \(K\) preserves the core as well as \(\mathcal{D}^-\) and \(\mathcal{D}^+\), so direct restriction descends. In the reflection construction of \cite[Definition 2.18]{LN}, the two approximation conflations and the (ET4) diagram defining \(p_X\) have prescribed terms in \(\mathcal{U}_{\mathcal{D}}\) and \(\mathcal{V}_{\mathcal{D}}\). Since \(K\) is extriangulated and preserves \(\mathcal{U}_{\mathcal{D}}\) and \(\mathcal{V}_{\mathcal{D}}\), \(Kp_X\) is a reflection of \(KX\) by \cite[Proposition 2.19]{LN}, and dually \(Km_X\) is a coreflection of \(KX\). The universal properties yield unique natural comparison isomorphisms in \(\mathcal{D}'/[\mathcal{W}_{\mathcal{D}'}]\), whose composite gives \(H_{\mathcal{D}'}K\cong\bar K H_{\mathcal{D}}\).
\end{proof}

We can now complete the proof of Theorem~\ref{thm:main}.

\begin{proof}[Proof of Theorem~\ref{thm:main}]
The construction of \(\mathcal{U}_{\mathcal{B}}\) and \(\mathcal{V}_{\mathcal{B}}\) and the adjunction identities give the eight inclusions
\[
\begin{array}{ll}
 i^*\mathcal{U}_{\mathcal{B}}\subseteq\mathcal{U}_{\mathcal{A}}, & i^!\mathcal{V}_{\mathcal{B}}\subseteq\mathcal{V}_{\mathcal{A}},\\
 i_*\mathcal{U}_{\mathcal{A}}\subseteq\mathcal{U}_{\mathcal{B}}, & i_*\mathcal{V}_{\mathcal{A}}\subseteq\mathcal{V}_{\mathcal{B}},\\
 j^*\mathcal{U}_{\mathcal{B}}\subseteq\mathcal{U}_{\mathcal{C}}, & j^*\mathcal{V}_{\mathcal{B}}\subseteq\mathcal{V}_{\mathcal{C}},\\
 j_!\mathcal{U}_{\mathcal{C}}\subseteq\mathcal{U}_{\mathcal{B}}, & j_*\mathcal{V}_{\mathcal{C}}\subseteq\mathcal{V}_{\mathcal{B}}.
\end{array}
\]
Applying Lemma~\ref{lem:heartadj} to the four adjunctions \(i^*\dashv i_*\), \(i_*\dashv i^!\), \(j_!\dashv j^*\), and \(j^*\dashv j_*\) yields the four adjunctions \(I^*\dashv I_*\dashv I^!\) and \(J_!\dashv J^*\dashv J_*\). In particular, \(I_*\) and \(J^*\) are exact functors between abelian categories; since \(i_*\) and \(j^*\) preserve both cotorsion classes, Lemma~\ref{lem:commute} also applies to them.

Because \(I_*\) is the direct restriction of \(i_*\), it is full by fullness of \(i_*\). If \(i_*f\) factors through \(\mathcal{W}_{\mathcal{B}}\), applying \(i^*\) and using \(i^*i_*\cong1\) shows that \(f\) factors through \(i^*\mathcal{W}_{\mathcal{B}}\subseteq\mathcal{U}_{\mathcal{A}}\); since \(H_{\mathcal{A}}\) vanishes on \(\mathcal{U}_{\mathcal{A}}\), \(f\) is zero in \(\mathcal{H}_{\mathcal{A}}\), so \(I_*\) is faithful.

For \(C\in P_{\mathcal{C}}\), we have \(j_!C\in\mathcal{B}^-\) by the proof of Lemma~\ref{lem:heartadj}, and the unit at \(\bar C\) for \(J_!\dashv J^*\) is represented in \(\mathcal{C}/[\mathcal{W}_{\mathcal{C}}]\) by the composite
\[
 C\longrightarrow j^*j_!C\xrightarrow{\ j^*p_{j_!C}\ } j^*(j_!C)^+.
\]
Indeed, under the reflection bijection the identity of \(H_{\mathcal{B}} j_!C\) corresponds to \(p_{j_!C}\), whose adjoint morphism under \(j_!\dashv j^*\) is the displayed composite. The first arrow is invertible by full faithfulness of \(j_!\), and by Lemma~\ref{lem:commute} the second is a reflection of \(j^*j_!C\cong C\in\mathcal{C}^+\), hence invertible in \(\mathcal{C}/[\mathcal{W}_{\mathcal{C}}]\). Thus \(J_!\) is fully faithful. Dually, \(j_*C\in\mathcal{B}^+\) and the counit of \(J^*\dashv J_*\) at \(\bar C\) is represented by
\[
 j^*((j_*C)^-)\xrightarrow{\ j^*m_{j_*C}\ } j^*j_*C\longrightarrow C,
\]
whose first arrow is a coreflection of \(j^*j_*C\cong C\in\mathcal{C}^-\) and whose second arrow is the invertible counit of \(j^*\dashv j_*\); thus \(J_*\) is fully faithful.

It remains to verify \(\ker J^*=\operatorname{Im} I_*\). The inclusion \(\operatorname{Im} I_*\subseteq\ker J^*\) follows from \(j^*i_*=0\). Conversely, let \(X\in P_{\mathcal{B}}\) satisfy \(J^*\bar X=0\). Then \(j^*X\in\mathcal{W}_{\mathcal{C}}\) because its identity factors through \(\mathcal{W}_{\mathcal{C}}\). Using the two conflations \eqref{eq:weakconf}, we deduce from \eqref{eq:weakterms} and the definitions of \(\mathcal{U}_{\mathcal{B}}\) and \(\mathcal{V}_{\mathcal{B}}\) that \(T_X\in\mathcal{U}_{\mathcal{B}}\) and \(F_X\in\mathcal{V}_{\mathcal{B}}\). Applying the cohomological functor \(H_{\mathcal{B}}\) (which vanishes on \(\mathcal{U}_{\mathcal{B}}\) and \(\mathcal{V}_{\mathcal{B}}\)) yields an epimorphism and a monomorphism
\[
 H_{\mathcal{B}}(i_*i^!X)\twoheadrightarrow \bar X \lhook\joinrel\longrightarrow H_{\mathcal{B}}(i_*i^*X).
\]
By Lemma~\ref{lem:commute}, \(H_{\mathcal{B}}(i_*i^!X)\) and \(H_{\mathcal{B}}(i_*i^*X)\) lie in \(\operatorname{Im} I_*\). Fullness of \(I_*\) lifts their composite to a morphism in \(\mathcal{H}_{\mathcal{A}}\), and exactness of \(I_*\) carries its image to the image of the composite, which is isomorphic to \(\bar X\). Hence \(\bar X\in\operatorname{Im} I_*\), completing the verification of the abelian recollement axioms.
\end{proof}

\begin{remark}\label{rem:weak-suffices}
The verification of \(\ker J^*=\operatorname{Im} I_*\) above uses only the memberships \(T_X\in\mathcal{U}_{\mathcal{B}}\) and \(F_X\in\mathcal{V}_{\mathcal{B}}\) given by \eqref{eq:weakterms} in any \(s\)-recollement, without requiring \eqref{eq:standard}. Indeed, complete glued cotorsion pairs do occur in non-normalized \(s\)-recollements: equipping the category \(\mathcal{B}\) of Example~\ref{ex:weak} with the split exact structure gives a non-normalized \(s\)-recollement in which the trivial cotorsion pairs \((0,0)\) on \(\mathcal{A}\) and \((\operatorname{vect}_k,\operatorname{vect}_k)\) on \(\mathcal{C}\) can be glued to the complete cotorsion pair \((\mathcal{B},\mathcal{B})\); taking its direct product with Example~\ref{ex:B2-hearts} then yields a non-normalized \(s\)-recollement with a complete glued cotorsion pair whose three hearts form the non-split abelian recollement of \(\operatorname{rep}_k Q\) by \(\operatorname{vect}_k\).
\end{remark}

\subsection{Comparison with direct restriction and the \texorpdfstring{\(\mathcal{B}_2\)}{B2} example}
Combining Theorems~\ref{thm:reconstruct}(2) and~\ref{thm:main} yields the following consequence for hearts.

\begin{corollary}\label{cor:recovered}
Suppose the \(s\)-recollement is normalized, \(\mathcal{A}\) is Krull--Schmidt, and a complete cotorsion pair \((\mathcal{U},\mathcal{V})\) in \(\mathcal{B}\) satisfies \eqref{eq:closures}. Then the hearts of \((i^*\mathcal{U},i^!\mathcal{V})\), \((\mathcal{U},\mathcal{V})\), and \((j^*\mathcal{U},j^*\mathcal{V})\) form the abelian recollement of Theorem~\ref{thm:main}.
\end{corollary}

Let us compare the six preservation conditions in Ma and Zhou \cite[Theorem 5.3]{MZ} as inclusions of subcategories. Working in the recollement framework of \cite{WWZ} with (WIC) and enough projectives and injectives, Ma and Zhou start with a cotorsion pair in \(\mathcal{B}\), assume exactness of \(i^*,i^!\) in the sense of \cite[Definition 2.13]{WWZ} (which also requires preserving compatible morphisms) together with six preservation conditions, and obtain cotorsion pairs on \(\mathcal{A}\) and \(\mathcal{C}\) and a heart recollement by direct restriction. In our \(s\)-recollement setting, all six functors are extriangulated, and starting from a complete glued pair in a normalized \(s\)-recollement, two of the six conditions---namely \(i_*i^*\mathcal{U}_{\mathcal{B}}\subseteq\mathcal{U}_{\mathcal{B}}\) and \(j_*j^*\mathcal{V}_{\mathcal{B}}\subseteq\mathcal{V}_{\mathcal{B}}\)---hold by the construction of \(\mathcal{U}_{\mathcal{B}}\) and \(\mathcal{V}_{\mathcal{B}}\). The remaining four conditions can be rewritten in terms of the classes in \(\mathcal{A}\) and \(\mathcal{C}\): since \(j^*\) recovers \(\mathcal{U}_{\mathcal{C}}\) and \(\mathcal{V}_{\mathcal{C}}\), \(j_*j^*\mathcal{U}_{\mathcal{B}}\subseteq\mathcal{U}_{\mathcal{B}}\) and \(j_!j^*\mathcal{V}_{\mathcal{B}}\subseteq\mathcal{V}_{\mathcal{B}}\) are equivalent respectively to
\[
 i^*j_*(\mathcal{U}_{\mathcal{C}})\subseteq\mathcal{U}_{\mathcal{A}},\qquad i^!j_!(\mathcal{V}_{\mathcal{C}})\subseteq\mathcal{V}_{\mathcal{A}}.
\]
For \(i_*i^!\mathcal{U}_{\mathcal{B}}\subseteq\mathcal{U}_{\mathcal{B}}\), testing on \(j_!U\) gives \(i^!j_!(\mathcal{U}_{\mathcal{C}})\subseteq\mathcal{U}_{\mathcal{A}}\); conversely, if \(i^!j_!(\mathcal{U}_{\mathcal{C}})\subseteq\mathcal{U}_{\mathcal{A}}\), then applying \(i^!\) to the first conflation in \eqref{eq:standard} for \(X\in\mathcal{U}_{\mathcal{B}}\) shows that both outer terms lie in \(\mathcal{U}_{\mathcal{A}}\), so \(i^!X\in\mathcal{U}_{\mathcal{A}}\) by extension closure. Dually, \(i_*i^*\mathcal{V}_{\mathcal{B}}\subseteq\mathcal{V}_{\mathcal{B}}\) is equivalent to \(i^*j_*(\mathcal{V}_{\mathcal{C}})\subseteq\mathcal{V}_{\mathcal{A}}\). Composing with the heart functor of the codomain in Theorem~\ref{thm:main} does not require any of these four conditions once a complete glued pair is given.

The following example in \(\mathcal{B}_2\) from \eqref{eq:B_m} shows that direct restriction fails while Theorem~\ref{thm:main} produces a non-split abelian recollement with three nonzero hearts.

\begin{example}\label{ex:B2-hearts}
Using the notation of \eqref{eq:B_m} with \(m=2\) and \(Q:1\to2\), in \(\mathcal{B}_2\) (ten indecomposable objects), take the cotorsion pairs on \(\mathcal{A}_2\) and \(\mathcal{C}_2\) given by
\[
\begin{aligned}
 \mathcal{U}_{\mathcal{A}}&=\operatorname{add}\{k[0],k[2]\}, & \mathcal{V}_{\mathcal{A}}&=\operatorname{add}\{k[0],k[2],k[3]\},\\
 \mathcal{U}_{\mathcal{C}}&=\mathcal{V}_{\mathcal{C}}=\operatorname{add}\{k[0],k[2]\}.
\end{aligned}
\]
They are complete by the shift triangles \(k[t]\to0\to k[t+1]\). By Theorem~\ref{thm:glue}, the glued pair
\[
\begin{aligned}
 \mathcal{U}_{\mathcal{B}}&=\mathcal{W}_{\mathcal{B}}=\operatorname{add}\{S_2[0],S_2[2],P_1[0],P_1[2]\},\\
 \mathcal{V}_{\mathcal{B}}&=\operatorname{add}(\mathcal{W}_{\mathcal{B}}\cup\{S_2[3],S_1[0],S_1[2]\})
\end{aligned}
\]
is complete. The hearts \(\mathcal{H}_{\mathcal{A}}\) and \(\mathcal{H}_{\mathcal{C}}\) each have the single nonzero indecomposable object \(\overline{k[1]}\) (so \(\mathcal{H}_{\mathcal{A}}\simeq\mathcal{H}_{\mathcal{C}}\simeq\operatorname{vect}_k\)), while the preheart \(P_{\mathcal{B}}\) is \(\operatorname{add}(\mathcal{W}_{\mathcal{B}}\cup\{S_2[1],P_1[1],S_1[1]\})\): indeed, \(S_2[1]\) and \(P_1[1]\) use the shift triangles \(X[0]\to0\to X[1]\) and \(X[1]\to0\to X[2]\), \(S_1[1]\) uses \(S_1[0]\to0\to S_1[1]\) and \(S_1[1]\to S_2[2]\to P_1[2]\), and \(S_1[0],S_1[2],S_2[3]\) have no nonzero morphisms into \(\mathcal{W}_{\mathcal{B}}\) and their \([1]\)-shifts lie outside \(\mathcal{U}_{\mathcal{B}}\), so they cannot lie in \(\mathcal{B}^-\). Since no nonzero morphism between \(S_2[1],P_1[1],S_1[1]\) factors through \(\mathcal{W}_{\mathcal{B}}\), the objects \(\overline{S_2[1]},\overline{P_1[1]},\overline{S_1[1]}\) yield \(\mathcal{H}_{\mathcal{B}}\simeq\operatorname{rep}_k Q\).

Two of the six conditions in \cite[Theorem 5.3]{MZ} fail here:
\[
 i_*i^*\mathcal{V}_{\mathcal{B}}\not\subseteq\mathcal{V}_{\mathcal{B}}\quad(S_1[0]\mapsto S_2[1]),\qquad
 j_*j^*\mathcal{U}_{\mathcal{B}}\not\subseteq\mathcal{U}_{\mathcal{B}}\quad(P_1[0]\mapsto S_1[0]).
\]
Direct restriction fails because \(k[0]\in\mathcal{W}_{\mathcal{C}}\) satisfies \(j_*k[0]=S_1[0]\notin P_{\mathcal{B}}\). Nevertheless, the composed functors of Theorem~\ref{thm:main} yield the standard recollement of \(\operatorname{rep}_k Q\) by \(\operatorname{vect}_k\): on \(\overline{S_2[1]},\overline{P_1[1]},\overline{S_1[1]}\),
\[
\begin{array}{c|ccc}
 &\overline{S_2[1]}&\overline{P_1[1]}&\overline{S_1[1]}\\ \hline
 I^*&k&0&0\\
 I^!&k&k&0\\
 J^*&0&k&k
\end{array}
\qquad
 I_*(k)=\overline{S_2[1]},\quad J_!(k)=\overline{P_1[1]},\quad J_*(k)=\overline{S_1[1]}.
\]
Note that \(i^*S_1[1]=k[2]\ne0\), yet \(I^*\overline{S_1[1]}=0\) because \(k[2]\in\mathcal{W}_{\mathcal{A}}\) vanishes under \(H_{\mathcal{A}}\).
\end{example}

\section{Twin hearts and the comparison bimorphism}\label{sec:twins}

\subsection{The comparison bimorphism and lifting through the core}
The proof of Theorem~\ref{thm:main} concluded by taking the image of a morphism in an abelian category. To see what replaces that step for a twin cotorsion pair, recall that a \emph{twin cotorsion pair} on \(\mathcal{D}\) consists of two complete cotorsion pairs \((\mathcal S,\mathcal{T})\) and \((\mathcal{U},\mathcal{V})\) with \(\mathcal S\subseteq\mathcal{U}\) (equivalently, \(\mathcal{V}\subseteq\mathcal{T}\)). Its core is \(\mathcal{W}=\mathcal{U}\cap\mathcal{T}\), and the defining conflations for \(\mathcal{D}^-\) and \(\mathcal{D}^+\) are
\[
 X\to W\to S,\qquad V\to W'\to X
 \qquad(W,W'\in\mathcal{W},\ S\in\mathcal S,\ V\in\mathcal{V}).
\]
We set \(P_{\mathcal{D}}=\mathcal{D}^-\cap\mathcal{D}^+\) and \(\mathcal{H}_{\mathcal{D}}=P_{\mathcal{D}}/[\mathcal{W}]\). In \(\mathcal{D}/[\mathcal{W}]\), the inclusions of \(\mathcal{D}^+/[\mathcal{W}]\) and \(\mathcal{D}^-/[\mathcal{W}]\) admit a left adjoint \(\sigma^+\) and a right adjoint \(\sigma^-\), respectively \cite[Corollary 2.16 and Proposition 2.19]{LN}. Writing \(\pi\) for the quotient functor, \(H_{\mathcal{D}}=\sigma^+\sigma^-\pi\simeq\sigma^-\sigma^+\pi\) agrees with \(\pi\) on \(P_{\mathcal{D}}\) and vanishes on \(\mathcal{U}\) and \(\mathcal{T}\) \cite[Proposition 2.33, Definition 2.34, and Remark 2.35]{LN}. By Liu--Nakaoka \cite[Proposition 2.25 and Theorem 2.32]{LN} and Liu--Yang--Zhou \cite[Theorem 3.13 and Example 4.4]{LYZ}, \(\mathcal{H}_{\mathcal{D}}\) is always quasi-abelian (hence preabelian and semi-abelian), but need not be abelian. Note that \(\mathcal{D}^-\) and \(\mathcal{D}^+\) are closed under direct summands: if \(X\oplus Y\to W\to S\) is a defining conflation for \(\mathcal{D}^-\) and \(X\to T_X\to S_X\) is a left \((\mathcal S,\mathcal{T})\)-approximation conflation, then extending \(X\to T_X\) by zero on \(Y\) factors it through \(W\) by \(\mathbb{E}(S,T_X)=0\); hence for every \(V\in\mathcal{V}\) the induced map \(\mathbb{E}(T_X,V)\to\mathbb{E}(X,V)\) vanishes while also being injective by \(\mathbb{E}(S_X,V)=0\), so \(T_X\in\mathcal{W}\) and \(X\in\mathcal{D}^-\), and the argument for \(\mathcal{D}^+\) is dual.

Hu and Zhou \cite[Theorems 1.1 and 3.8]{HuZhou} construct a recollement of additive ideal quotients from cotorsion pairs with a common core under additional compatibility conditions inside a single extriangulated category with enough projectives and injectives. Here our starting point is a given \(s\)-recollement equipped with twin cotorsion pairs on \(\mathcal{A}\) and \(\mathcal{C}\) whose two constituent pairs can be glued to complete cotorsion pairs in \(\mathcal{B}\) (which holds in any normalized \(s\)-recollement by Theorem~\ref{thm:glue}); we decorate the constituent classes and their cores \(\mathcal{W}_{\mathcal{A}}=\mathcal{U}_{\mathcal{A}}\cap\mathcal{T}_{\mathcal{A}}\), \(\mathcal{W}_{\mathcal{B}}=\mathcal{U}_{\mathcal{B}}\cap\mathcal{T}_{\mathcal{B}}\), and \(\mathcal{W}_{\mathcal{C}}=\mathcal{U}_{\mathcal{C}}\cap\mathcal{T}_{\mathcal{C}}\) with the corresponding category subscript. Recall that a \emph{bimorphism} is a morphism that is both monic and epic, and a category is \emph{balanced} if every bimorphism in it is invertible.

We first verify that the six induced heart functors, the four adjunctions, and the three full embeddings descend to twin hearts.

\begin{proposition}\label{prop:twin-adj}
Let an \(s\)-recollement be equipped with twin cotorsion pairs on \(\mathcal{A}\) and \(\mathcal{C}\), and suppose that both pairs of inverse-image classes in \(\mathcal{B}\) form complete cotorsion pairs. On preheart representatives, composing each of the six recollement functors with the heart functor of its codomain induces additive functors forming adjoint triples
\[
 I^*\dashv I_*\dashv I^!,\qquad J_!\dashv J^*\dashv J_*.
\]
The functors \(I_*,J_!,J_*\) are fully faithful, while \(I_*,J^*\) are direct restrictions on the quotients and preserve kernels and cokernels.
\end{proposition}
\begin{proof}
Let \(F:\mathcal{D}\rightleftarrows\mathcal{D}':G\) be an extriangulated adjunction between categories equipped with twin cotorsion pairs \((\mathcal S,\mathcal{T}),(\mathcal{U},\mathcal{V})\) on \(\mathcal{D}\) and \((\mathcal S',\mathcal{T}'),(\mathcal{U}',\mathcal{V}')\) on \(\mathcal{D}'\), and assume that \(F(\mathcal S)\subseteq\mathcal S'\), \(F(\mathcal{U})\subseteq\mathcal{U}'\), \(G(\mathcal{T}')\subseteq\mathcal{T}\), and \(G(\mathcal{V}')\subseteq\mathcal{V}\). Since \(F\mathcal{W}\subseteq\mathcal{U}'\) and \(G\mathcal{W}'\subseteq\mathcal{T}\), the composites \(H'F\) and \(HG\) vanish on \(\mathcal{W}\) and \(\mathcal{W}'\), respectively, and descend to the hearts. For \(X\in\mathcal{D}^-\), applying \(F\) to \(X\to W\to S\) and choosing a left approximation conflation \(FW\to T'\to S'\) with respect to \((\mathcal S',\mathcal{T}')\) gives \(T'\in\mathcal{W}'\) (as \(FW,S'\in\mathcal{U}'\)); composing the inflations by (ET4) gives \(FX\to T'\to L\) and \(FS\to L\to S'\), so \(L\in\mathcal S'\) and \(FX\in(\mathcal{D}')^-\). Dually, \(G((\mathcal{D}')^+)\subseteq\mathcal{D}^+\).

For \(X\in\mathcal{D}^-\) and \(Y\in(\mathcal{D}')^+\), morphisms \(X\to T\) (\(T\in\mathcal{T}\)) factor through \(W\) by \(\mathbb{E}(S,T)=0\), and morphisms \(U'\to Y\) (\(U'\in\mathcal{U}'\)) factor through the core term of the defining conflation \(V'\to W'\to Y\) for \(Y\in(\mathcal{D}')^+\) by \(\mathbb{E}(U',V')=0\). Passing to adjoint morphisms therefore identifies \([\mathcal{W}'](FX,Y)\) with \([\mathcal{W}](X,GY)\), and reflection at \(FX\) together with coreflection at \(GY\) yields the heart adjunction \(\bar F\dashv\bar G\). Applying this to the four adjunctions of the recollement (whose required inclusions follow from the definitions of the glued classes and the adjunction identities) gives the four heart adjunctions.

If an extriangulated functor \(K\) preserves all four classes, it preserves the core as well as \(\mathcal{D}^-\) and \(\mathcal{D}^+\), and \(H'K\simeq\bar K H\) by applying \(K\) to the reflection and coreflection constructions of \cite[Definition 2.18 and Proposition 2.19]{LN}. This applies to \(i_*\) and \(j^*\). Full faithfulness of \(I_*,J_!,J_*\) follows as in the proof of Theorem~\ref{thm:main}: \(I_*\) is full by fullness of \(i_*\) and faithful because \(i^*\mathcal{W}_{\mathcal{B}}\subseteq\mathcal{U}_{\mathcal{A}}\), while the unit of \(J_!\dashv J^*\) and counit of \(J^*\dashv J_*\) at \(Y\in P_{\mathcal{C}}\) are represented by
\[
 Y\longrightarrow j^*j_!Y\longrightarrow j^*(j_!Y)^+,\qquad
 j^*((j_*Y)^-)\longrightarrow j^*j_*Y\longrightarrow Y,
\]
whose factors are invertible in \(\mathcal{C}/[\mathcal{W}_{\mathcal{C}}]\). Having both adjoints, \(I_*\) and \(J^*\) preserve kernels and cokernels, hence monomorphisms and epimorphisms.
\end{proof}

We now prove Theorem~\ref{thm:twin-intro}.

\begin{proof}[Proof of Theorem~\ref{thm:twin-intro}]
Let \(Z=\bar X\in\ker J^*\), so \(j^*X\in\mathcal{W}_{\mathcal{C}}\). In \eqref{eq:weakconf}, write \(L=i_*i^*X\), \(R=i_*i^!X\), \(\eta:X\to L\), and \(\epsilon:R\to X\). By \eqref{eq:weakterms}, \(T_X\in\mathcal{U}_{\mathcal{B}}\) and \(F_X\in\mathcal{T}_{\mathcal{B}}\), while \(L\in\mathcal{B}^-\) and \(R\in\mathcal{B}^+\). Taking the adjoint morphism of the reflection of \(i^*X\) identifies \(m=H_{\mathcal{B}}\eta\), and dually \(p=H_{\mathcal{B}}\epsilon\). Let \(f:Y\to X\) represent a heart morphism with \(m\bar f=0\). On \(\mathcal{B}^-\), \(H_{\mathcal{B}}\) is reflection, so \(\eta f\) factors through \(\mathcal{U}_{\mathcal{B}}\) by \cite[Proposition 2.22(c)]{LN}. For every \(V\in\mathcal{V}_{\mathcal{B}}\), \(\mathbb{E}(T_X,V)=0\) makes \(\mathbb{E}(L,V)\to\mathbb{E}(X,V)\) surjective; since \((\eta f)^*\) vanishes on \(\mathbb{E}(L,V)\), \(f^*\) sends the extension class of \(V_X\to U_X\to X\) to zero. Hence \(f\) factors through \(U_X\) and \(\bar f=0\), proving \(m\) monic. Dually, if \(g:X\to Y\) satisfies \(\bar g p=0\), then \(g\epsilon\) factors through \(\mathcal{T}_{\mathcal{B}}\) by the dual of \cite[Proposition 2.22(c)]{LN}, and surjectivity of \(\mathbb{E}(S,R)\to\mathbb{E}(S,X)\) for \(S\in\mathcal S_{\mathcal{B}}\) forces \(g\) to factor through \(T^X\), proving \(p\) epic.

By full faithfulness of \(I_*\), the composite \(mp\) lifts uniquely to a morphism \(r_Z:I^!Z\to I^*Z\) fitting into the commutative triangle
\begin{center}
    \begin{tikzcd}
 I_*I^!Z \arrow[rr, "I_*r_Z"] \arrow[dr, "p"'] & & I_*I^*Z \\
 & Z \arrow[ur, "m"'] &
\end{tikzcd}
\end{center}
Applying \(I^*\) (which preserves cokernels), \(I^*p\) is epic while \(I^*m\) is invertible by the triangle identity and full faithfulness, so \(r_Z\) is epic. Applying \(I^!\) instead shows \(r_Z\) is monic. Since \(I_*\) preserves kernels and cokernels, \(mp=I_*r_Z\) is a bimorphism, which forces \(p\) to be monic and \(m\) to be epic as well. If \(r_Z\) is invertible, then \((mp)^{-1}m\) is a left inverse to the epimorphism \(p\), so \(p\) is an isomorphism and \(Z\in\operatorname{Im} I_*\). Conversely, for any object of \(\operatorname{Im} I_*\) both unit and counit are invertible by full faithfulness, hence so is \(r_Z\). Since \(J^*I_*=0\) and a semi-abelian heart is balanced if and only if it is abelian \cite[Remark 3.12]{LYZ}, the final assertions follow.
\end{proof}

Theorem~\ref{thm:twin-intro} characterizes when an object of \(\ker J^*\) lies in \(\operatorname{Im} I_*\). We next give a corresponding criterion for morphisms in \(\ker_{\mathrm{mor}}J^*\) (the ideal of morphisms in \(\mathcal{H}_{\mathcal{B}}\) sent to zero by \(J^*\)) to factor through \(\operatorname{Im} I_*\), which also yields a sufficient condition for \(\ker J^*=\operatorname{Im} I_*\) even when \(\mathcal{H}_{\mathcal{A}}\) is not balanced. The relevant condition on \(j^*\) is
\begin{equation}\label{eq:factor}
 j^*f=0\ \Longrightarrow\ f\text{ factors through an object of }\operatorname{Im} i_*.
\end{equation}
In a normalized \(s\)-recollement, \eqref{eq:factor} holds: composing \(f:X\to Y\) with \(Y\to j_*j^*Y\) has adjoint morphism \(j^*f=0\), so Hom exactness for the second conflation in \eqref{eq:standard} factors \(f\) through \(i_*i^!Y\). More generally, in any \(s\)-recollement, \eqref{eq:factor} is equivalent to faithfulness of \(j^*|_{\ker i^*}\): indeed, \eqref{eq:factor} implies injectivity of \(j^*\) on \(\operatorname{Hom}(T,F)\) for \(T\in\ker i^*,\ F\in\ker i^!\) (since \(\operatorname{Hom}(T,\operatorname{Im} i_*)=0\)); conversely, injectivity on these groups implies \(b_Yfa_X=0\) in \eqref{eq:trunc} when \(j^*f=0\), forcing \(b_Yf=0\) (via \(\operatorname{Hom}(\operatorname{Im} i_*,lY)=0\)) and hence factoring \(f\) through \(i_*i^!Y\). Using the isomorphism \(\operatorname{Hom}(T,Y)\cong\operatorname{Hom}(T,lY)\) from Proposition~\ref{prop:normal} and lifting \(T\to F\) through \(a_F:tF\to F\), this injectivity is equivalent to faithfulness of \(j^*|_{\ker i^*}\).

\begin{proposition}\label{prop:lift}
Assume the hypotheses of Theorem~\ref{thm:twin-intro}. For \(X,Y\in P_{\mathcal{B}}\), choose defining conflations
\[
 X\xrightarrow{a}W_X\to S_X,\qquad V_Y\to W_Y\xrightarrow{b}Y.
\]
Under \eqref{eq:factor}, for every \(f:X\to Y\) we have
\begin{equation}\label{eq:lift}
 \bar f\in[\operatorname{Im} I_*](\bar X,\bar Y)
 \quad\Longleftrightarrow\quad
 j^*f=j^*(bha)\quad\text{for some }h:W_X\to W_Y.
\end{equation}
If \eqref{eq:factor} holds and \(j^*\) is full on morphisms between objects of \(\mathcal{W}_{\mathcal{B}}\), then \(\ker_{\mathrm{mor}}J^*=[\operatorname{Im} I_*]\) and \(\ker J^*=\operatorname{Im} I_*\). Even without \eqref{eq:factor}, for \(X=Y\), \(f=1_X\), and \(\bar X\in\ker J^*\), the test \eqref{eq:lift} characterizes \(\bar X\in\operatorname{Im} I_*\) whenever \(\mathcal{B}\) is idempotent complete and \(\operatorname{End}_{\mathcal{B}}(X)\) is an exchange ring.
\end{proposition}
\begin{proof}
By \(\mathbb{E}(\mathcal S,\mathcal{W})=0=\mathbb{E}(\mathcal{W},\mathcal{V})\), \(a\) is a left \(\mathcal{W}_{\mathcal{B}}\)-approximation and \(b\) is a right \(\mathcal{W}_{\mathcal{B}}\)-approximation. If \(\bar f\) factors through \(I_*\bar A\), lifting the two factors and subtracting their composite from \(f\) leaves a morphism factoring through \(\mathcal{W}_{\mathcal{B}}\), hence of the form \(bha\); applying \(j^*\) gives \(j^*f=j^*(bha)\) (without \eqref{eq:factor}). Conversely, under \eqref{eq:factor} this equality factors \(f-bha\) through some \(i_*A\), and applying \(H_{\mathcal{B}}\) with \(H_{\mathcal{B}} i_*\simeq I_*H_{\mathcal{A}}\) yields \(\bar f\in[\operatorname{Im} I_*]\).

If \(J^*\bar f=0\), write \(j^*f=vu\) through some \(W\in\mathcal{W}_{\mathcal{C}}\). Since \(j^*\) preserves defining conflations, orthogonality yields \(u=u'(j^*a)\) and \(v=(j^*b)v'\), fitting into the commutative diagram
\begin{center}

    \begin{tikzcd}[row sep=large]
 j^*X \arrow[r, "j^*a"] \arrow[dr, "u"'] \arrow[rrr, bend left=20, "j^*f"] & j^*W_X \arrow[d, "u'"] \arrow[r, dashed, "v'u'"] & j^*W_Y \arrow[r, "j^*b"] & j^*Y \\
 & W \arrow[ur, "v'"] \arrow[urr, "v"'] & &
\end{tikzcd}

\end{center}
Fullness of \(j^*\) on \(\mathcal{W}_{\mathcal{B}}\) lifts \(v'u'\) to \(h:W_X\to W_Y\) (so \(j^*h=v'u'\)), proving \(\ker_{\mathrm{mor}}J^*=[\operatorname{Im} I_*]\). Applying this to \(1_Z\) for \(Z\in\ker J^*\) shows that \(Z\) is a direct summand of some \(I_*A\) (say \(ts=1_Z\)), whence the unit \(\mu_Z:Z\to I_*I^*Z\) has inverse \(t\mu_{I_*A}^{-1}I_*I^*(s)\) by naturality, so \(Z\in\operatorname{Im} I_*\).

For the final assertion, set \(g=bha\) with \(j^*g=1_{j^*X}\). By the exchange property as in Lemma~\ref{lem:exchange}, choose complementary idempotents \(u=gc\) and \(1-u=(1-g)d\) and split them to write \(X=X_1\oplus X_0\). The identity of \(X_1\) factors through \(W_Y\) (so \(X_1\in\mathcal{W}_{\mathcal{B}}\)), while \(j^*X_0=0\) since \(j^*(1-u)=0\), giving \(X_0\simeq i_*A\) and \(H_{\mathcal{B}} X\simeq I_*H_{\mathcal{A}} A\).
\end{proof}

In a normalized \(s\)-recollement, a sufficient condition for fullness of \(j^*\) on \(\mathcal{W}_{\mathcal{B}}\) is that \(\mathbb{E}_{\mathcal{A}}(i^*W,i^!W')=0\) for all \(W,W'\in\mathcal{W}_{\mathcal{B}}\): by \eqref{eq:extadj}, this group is \(\mathbb{E}_{\mathcal{B}}(W,i_*i^!W')\), which is the obstruction to lifting \(W\to j_*j^*W'\) along the unit \(W'\to j_*j^*W'\).

\subsection{Examples on the fork quiver}\label{subsec:fork}
We now realize a non-invertible bimorphism as \(r_Z\) on the fork quiver \(1\to2\leftarrow 3\), keeping the recollement and the non-balanced heart \(\mathcal{H}_{\mathcal{A}}\) fixed while varying only the cotorsion pair on \(\mathcal{C}\).

Let \(Q\) be the fork quiver \(1\to2\leftarrow 3\) with left subquiver \(1\to2\). Retaining the simple and projective representations \(S_2,P_1,S_1\) of \(1\to2\) from Section~\ref{sec:cotorsion} by extending them by zero at vertex \(3\), we set
\[
 P_3=(0\to k\leftarrow k),\qquad S_3=(0\to0\leftarrow k),\qquad I_2=(k\to k\leftarrow k),
\]
where arrows between copies of \(k\) are identities. Splitting off the kernels of the two linear maps into vertex \(2\), and decomposing the remaining subspaces at vertex \(2\) via their intersection and complements, shows that \(S_2,P_1,S_1,P_3,S_3,I_2\) give a complete list of indecomposable representations of \(Q\) up to isomorphism, all with endomorphism ring \(k\). Their Auslander--Reiten quiver in \(\operatorname{rep}_k Q\) (with dashed arrows indicating \(\tau\)) is
\[
\begin{tikzcd}[column sep=small,row sep=small]
 & P_1 \arrow[dr] & & S_3 \arrow[ll, dashed] \\
 S_2 \arrow[ur] \arrow[dr] & & I_2 \arrow[ll, dashed] \arrow[ur] \arrow[dr] & \\
 & P_3 \arrow[ur] & & S_1 \arrow[ll, dashed]
\end{tikzcd}
\]

In the bounded derived categories of finite-dimensional representations, \(i_*\) extends by zero at vertex \(3\), \(i^!\) restricts to \(1\to 2\), \(j^*\) evaluates at vertex \(3\) (with \(j_!k=P_3\), \(j_*k=S_3\)), and \(i^*\) is the left derived functor of taking the quotient at vertex \(2\) by the image from vertex \(3\). The projective resolutions \(0\to S_2\to P_3\to S_3\to0\) and \(0\to S_2\to P_1\oplus P_3\to I_2\to0\) give
\[
\begin{array}{c|cccccc}
 &S_2[t]&P_1[t]&S_1[t]&P_3[t]&S_3[t]&I_2[t]\\ \hline
 i^*&S_2[t]&P_1[t]&S_1[t]&0&S_2[t+1]&S_1[t]\\
 i^!&S_2[t]&P_1[t]&S_1[t]&S_2[t]&0&P_1[t]\\
 j^*&0&0&0&k[t]&k[t]&k[t] .
\end{array}
\]
We take \(\mathcal{A}=\mathcal{B}_3\) from \eqref{eq:B_m}, take \(\mathcal{C}=\operatorname{add}\{k[0],\dots,k[3]\}\), and let \(\mathcal{B}\) be their common inverse image under \(i^*,i^!,j^*\), namely \(\operatorname{add}(i_*\mathcal{A}\cup\{P_3[t],S_3[t],I_2[t]:0\le t\le3\})\). Both standard triangles restrict to \(\mathcal{B}\) and the two \(\mathbb{E}^{-1}\)-vanishing conditions in Reminder~\ref{rem:weak} are inherited, giving a normalized \(s\)-recollement with \(i^!P_3=S_2\). Moreover, \(\mathcal{B}\) is connected: inclusions and projections connect the six indecomposable representations in each shift \(t\in\{0,1,2,3\}\), and the nonzero morphisms \(S_1[t]\to S_2[t+1]\) (\(0\le t\le 3\)) connect successive shifts and attach \(S_2[4]\).

To build a non-balanced twin cotorsion pair on \(\mathcal{A}=\mathcal{B}_3\), we glue the following pairs in the derived recollement for \(1\to2\) of Section~\ref{sec:cotorsion} (where each entry lists the generators of its additive closure):
\[
{\small\setlength{\arraycolsep}{4pt}
\begin{array}{c|cccc}
 &\mathcal S&\mathcal{T}&\mathcal{U}&\mathcal{V}\\ \hline
 \text{vertex }2&k[0],k[4]&k[0],k[1],k[2],k[4]&k[0],k[1],k[2],k[4]&k[2],k[4]\\
 \text{vertex }1&k[0],k[2]&k[0],k[2],k[3]&k[0],k[2]&k[0],k[2],k[3]
\end{array}}
\]
In each row and for each of the two pairs \((\mathcal S,\mathcal{T})\) and \((\mathcal{U},\mathcal{V})\), the right index set is the complement of \(\{t-1:t\in L,\ t>0\}\) (taken inside \(\{0,1,2,3,4\}\) for vertex \(2\) and inside \(\{0,1,2,3\}\) for vertex \(1\)) for the corresponding left index set \(L\), which ensures orthogonality and completeness via the shift triangles \(k[t]\to0\to k[t+1]\). By Theorem~\ref{thm:glue}, gluing yields a twin cotorsion pair on \(\mathcal{A}=\mathcal{B}_3\):
\[
\begin{array}{c|l}
 \mathcal S_{\mathcal{A}} & S_2[0],S_2[4],P_1[0],P_1[2]\\
 \mathcal{T}_{\mathcal{A}} & S_2[0],S_2[1],S_2[2],S_2[4],P_1[0],P_1[2],S_1[0],S_1[2],S_1[3]\\
 \mathcal{U}_{\mathcal{A}} & S_2[0],S_2[1],S_2[2],S_2[4],P_1[0],P_1[2],S_1[0]\\
 \mathcal{V}_{\mathcal{A}} & S_2[2],S_2[4],P_1[2],S_1[0],S_1[2],S_1[3],
\end{array}
\]
with core \(\mathcal{W}_{\mathcal{A}}=\mathcal{U}_{\mathcal{A}}\). The defining conflations \(S_1[0]\to S_2[1]\to P_1[1]\), \(P_1[1]\to0\to P_1[2]\); \(S_1[0]\to0\to S_1[1]\), \(S_1[1]\to S_2[2]\to P_1[2]\); and \(S_2[2]\to0\to S_2[3]\), \(S_2[3]\to0\to S_2[4]\) show that \(P_1[1],S_1[1],S_2[3]\in P_{\mathcal{A}}\), while \(S_1[2],S_1[3]\in\mathcal{T}_{\mathcal{A}}\setminus\mathcal{W}_{\mathcal{A}}\) and \(P_1[3]\) (with \(\operatorname{Hom}(P_1[3],\mathcal{W}_{\mathcal{A}})=0\) and \(P_1[4]\notin\mathcal{A}\)) are excluded. Thus \(\mathcal{H}_{\mathcal{A}}\) is generated by \(\overline{P_1[1]},\overline{S_1[1]},\overline{S_2[3]}\), each with endomorphism ring \(k\), and its only nonzero off-diagonal Hom space is spanned by \(v:\overline{P_1[1]}\to\overline{S_1[1]}\), the class of the \([1]\)-shift of the canonical quotient \(P_1\to S_1\). Since postcomposition with \(v\) is injective on morphisms from \(\overline{P_1[1]},\overline{S_1[1]},\overline{S_2[3]}\) and precomposition with \(v\) is injective on morphisms into \(\overline{P_1[1]},\overline{S_1[1]},\overline{S_2[3]}\), \(v\) is a bimorphism; yet \(\operatorname{Hom}_{\mathcal{H}_{\mathcal{A}}}(\overline{S_1[1]},\overline{P_1[1]})=0\), so \(v\) is not invertible and \(\mathcal{H}_{\mathcal{A}}\) is non-balanced.

\begin{example}\label{ex:fork}
On \(\mathcal{C}\), choose the twin cotorsion pair with \((\mathcal S_{\mathcal{C}},\mathcal{T}_{\mathcal{C}})=(\mathcal{U}_{\mathcal{C}},\mathcal{V}_{\mathcal{C}})\) given by \(\mathcal{U}_{\mathcal{C}}=\operatorname{add}\{k[0],k[1],k[3]\}\) and \(\mathcal{V}_{\mathcal{C}}=\operatorname{add}\{k[1],k[3]\}\). Both constituent pairs can be glued to complete cotorsion pairs, both hearts \(\mathcal{H}_{\mathcal{A}}\) and \(\mathcal{H}_{\mathcal{C}}\) are nonzero (\(\mathcal{H}_{\mathcal{C}}\simeq\operatorname{vect}_k\) generated by \(\overline{k[2]}\)), and
\[
 \overline{I_2[1]}\in\ker J^*\setminus\operatorname{Im} I_*,\qquad r_{\overline{I_2[1]}}=v.
\]
\end{example}
\begin{proof}
Using the shift triangles \(k[t]\to0\to k[t+1]\) (as in the construction of the twin cotorsion pair on \(\mathcal{A}\) above) and Theorem~\ref{thm:glue}, both pairs in \(\mathcal{B}\) are complete, with twin core \(\operatorname{add}(i_*\mathcal{W}_{\mathcal{A}}\cup\{P_3[1],S_3[1],S_3[3]\})\). Shifting the distinguished triangles \(P_3\to I_2\to S_1\to P_3[1]\) and \(P_1\to I_2\to S_3\to P_1[1]\) yields conflations
\[
 S_1[0]\to P_3[1]\to I_2[1],\qquad I_2[1]\to S_3[1]\to P_1[2]
\]
with \(S_1[0]\in\mathcal{V}_{\mathcal{B}}\), \(P_1[2]\in\mathcal S_{\mathcal{B}}\), and middle terms in \(\mathcal{W}_{\mathcal{B}}\). Thus \(I_2[1]\in P_{\mathcal{B}}\) and \(j^*I_2[1]=k[1]\in\mathcal{W}_{\mathcal{C}}\). At \(I_2[1]\), the counit and unit are the \([1]\)-shifts of the inclusion \(P_1\to I_2\) and quotient \(I_2\to S_1\), displayed vertexwise at vertices \(1,2,3\) as
\begin{center}
    \begin{tikzcd}[row sep=small,column sep=small]
 P_1\colon & k \arrow[r, "1"] \arrow[d, "1"'] & k \arrow[d, "1"] & 0 \arrow[l, "0"'] \arrow[d, "0"] \\
 I_2\colon & k \arrow[r, "1"] \arrow[d, "1"'] & k \arrow[d, "0"] & k \arrow[l, "1"'] \arrow[d, "0"] \\
 S_1\colon & k \arrow[r, "0"] & 0 & 0 \arrow[l, "0"']
\end{tikzcd}
\end{center}
whose composite is the identity at vertex \(1\) and zero at vertices \(2\) and \(3\), hence represents \(v\) in \(\mathcal{H}_{\mathcal{A}}\). By Theorem~\ref{thm:twin-intro}, \(\overline{I_2[1]}\notin\operatorname{Im} I_*\).
\end{proof}

\begin{example}\label{ex:fork-positive}
Keep the same recollement and twin cotorsion pair on \(\mathcal{A}\), and take on \(\mathcal{C}\) the twin cotorsion pair with \((\mathcal S_{\mathcal{C}},\mathcal{T}_{\mathcal{C}})=(\mathcal{U}_{\mathcal{C}},\mathcal{V}_{\mathcal{C}})\) given by \(\mathcal{U}_{\mathcal{C}}=\operatorname{add}\{k[0],k[2],k[3]\}\) and \(\mathcal{V}_{\mathcal{C}}=\operatorname{add}\{k[0],k[3]\}\). Then \(\ker_{\mathrm{mor}}J^*=[\operatorname{Im} I_*]\) and \(\ker J^*=\operatorname{Im} I_*\) even though \(\mathcal{H}_{\mathcal{A}}\) is non-balanced, while both \(j^*|_{\mathcal{W}_{\mathcal{B}}}\) and \(J^*\) fail to be full.
\end{example}
\begin{proof}
Again the shift triangles \(k[t]\to0\to k[t+1]\) and Theorem~\ref{thm:glue} give completeness, with \(\overline{k[1]}\) generating \(\mathcal{H}_{\mathcal{C}}\simeq\operatorname{vect}_k\) and core \(\mathcal{W}_{\mathcal{B}}\) generated by \(i_*\mathcal{W}_{\mathcal{A}},P_3[0],S_3[0],I_2[0],S_3[3]\). Besides \(P_1[1],S_1[1],S_2[3]\), the conflations
\[
\begin{array}{c|cc}
 &\mathcal{B}^+&\mathcal{B}^-\\ \hline
 P_3[1]&S_3[0]\to S_2[1]\to P_3[1]&P_3[1]\to0\to P_3[2]\\
 S_3[1]&S_3[0]\to0\to S_3[1]&S_3[1]\to S_2[2]\to P_3[2]\\
 I_2[1]&S_1[0]\oplus S_3[0]\to S_2[1]\to I_2[1]&I_2[1]\to S_2[2]\to P_1[2]\oplus P_3[2]
\end{array}
\]
show that \(P_3[1],S_3[1],I_2[1]\in P_{\mathcal{B}}\), while \(S_1[2],S_1[3],P_1[3]\) and all indecomposable objects in shifts \(2\) and \(3\) with nonzero component at vertex \(3\) other than \(S_3[3]\in\mathcal{W}_{\mathcal{B}}\) are excluded (in shift \(2\), \(j^*\) maps \(P_3[2],S_3[2],I_2[2]\) to \(k[2]\in\mathcal{U}_{\mathcal{C}}\setminus\mathcal{W}_{\mathcal{C}}\), which lies outside \(P_{\mathcal{C}}\); and for \(Z=P_3[3]\) or \(I_2[3]\), no defining conflation \(V\to W\to Z\) with \(W\in\mathcal{W}_{\mathcal{B}}\) can exist: since \(j^*V\in\operatorname{add}\{k[0],k[3]\}\), we have \(\mathbb{E}_{\mathcal{C}}(k[3],j^*V)=0\), so \(1_{k[3]}:k[3]\to j^*Z\) must lift along \(j^*W\to j^*Z\), which fails because only \(S_3[3]\in\mathcal{W}_{\mathcal{B}}\) maps onto \(k[3]\), yet \(\operatorname{Hom}(S_3,Z[-3])=0\)).

Thus every object of \(\mathcal{H}_{\mathcal{B}}\) is a direct sum of \(\overline{P_1[1]},\overline{S_1[1]},\overline{S_2[3]},\overline{P_3[1]},\overline{S_3[1]},\overline{I_2[1]}\), whose images under \(j^*\) are \(0\) or \(k[1]\). Any morphism between sums of \(k[1]\) factoring through \(\operatorname{add}\{k[0],k[3]\}\) is zero before passing to the quotient, so every morphism in \(\ker_{\mathrm{mor}}J^*\) has a representative \(f\) with \(j^*f=0\). Applying Proposition~\ref{prop:lift} with \(h=0\) gives \(\ker_{\mathrm{mor}}J^*=[\operatorname{Im} I_*]\) and \(\ker J^*=\operatorname{Im} I_*\).

Finally, because the arrow \(3\to2\) is zero in \(S_3\) and the identity in \(P_3\), we have \(\operatorname{Hom}(S_3,P_3)=0\). Thus \(1_{k[0]}\) does not lift to \(S_3[0]\to P_3[0]\) in \(\mathcal{W}_{\mathcal{B}}\), and \(1_{\overline{k[1]}}\) does not lift to \(\overline{S_3[1]}\to\overline{P_3[1]}\) in \(\mathcal{H}_{\mathcal{B}}\), so neither \(j^*|_{\mathcal{W}_{\mathcal{B}}}\) nor \(J^*\) is full.
\end{proof}

\subsection{Strict twin cotorsion pairs with a Kronecker representation heart}\label{subsec:kronecker}
In contrast to the non-abelian heart in Subsection~\ref{subsec:fork}, a \emph{strict} twin cotorsion pair (\(\mathcal S\subsetneq\mathcal{U}\), equivalently \(\mathcal{V}\subsetneq\mathcal{T}\)) can also have an abelian representation category as its heart, together with its standard abelian recollement.

Let \(Q_r\) have \(r\ge1\) arrows \(1\to2\) and set \(\mathcal R=\operatorname{rep}_k Q_r\) (finite-dimensional over a field \(k\)). A representation \(M=(X,Y;f_1,\ldots,f_r)\) defines \(d_M=(f_1,\ldots,f_r):X^{\oplus r}\to Y\). For \(L\in\operatorname{vect}_k\), we write \(S_2(L)=(0,L)\), \(P_1(L)=(L,L^{\oplus r};\iota_1,\ldots,\iota_r)\) (where \(\iota_1,\ldots,\iota_r:L\to L^{\oplus r}\) are the canonical coordinate inclusions), and \(S_1(L)=(L,0)\); we write \(S_2=S_2(k)\), \(P_1=P_1(k)\), \(S_1=S_1(k)\), and denote the subcategory of projective representations by \(\mathcal P\).

\begin{proposition}\label{thm:kronecker}
In the standard derived recollement of \(D^b(\mathcal R)\) by two copies of \(D^b(\operatorname{vect}_k)\), restrict the two copies of \(D^b(\operatorname{vect}_k)\) to shifts \(0,\ldots,4\) in \(\mathcal{A}\) and \(0,\ldots,3\) in \(\mathcal{C}\), so the middle category is \(\mathcal{B}=\operatorname{add}\{\mathcal R[0],\ldots,\allowbreak\mathcal R[3],S_2[4]\}\). Take the twin cotorsion pairs on \(\mathcal{A}\) and \(\mathcal{C}\) whose additive-closure generators are
\[
{\small\setlength{\arraycolsep}{4pt}
\begin{array}{c|cccc}
 &\mathcal S&\mathcal{T}&\mathcal{U}&\mathcal{V}\\ \hline
 \mathcal{A}&k[0],k[2]&k[0],k[2],k[3],k[4]&k[0],k[2],k[4]&k[0],k[2],k[4]\\
 \mathcal{C}&k[0],k[2]&k[0],k[2],k[3]&k[0],k[2]&k[0],k[2],k[3] .
\end{array}}
\]
Then the recollement is normalized, the twin cotorsion pairs on \(\mathcal{A}\) and \(\mathcal{B}\) are strict, the objects in shift \(1\) identify \(\mathcal{H}_{\mathcal{A}},\mathcal{H}_{\mathcal{B}},\mathcal{H}_{\mathcal{C}}\) with \(\operatorname{vect}_k,\mathcal R,\operatorname{vect}_k\), and the induced functors give the standard abelian recollement
\[
\begin{array}{lll}
 I^*M=\operatorname{coker}d_M,& I^!M=Y,& J^*M=X,\\
 I_*L=S_2(L),& J_!L=P_1(L),& J_*L=S_1(L).
\end{array}
\]
\end{proposition}
\begin{proof}
Every \(M\in\mathcal R\) admits a functorial projective resolution
\[
 0\longrightarrow K=S_2(X^{\oplus r})\longrightarrow D=P_1(X)\oplus S_2(Y)\longrightarrow M\longrightarrow0,
\]
with maps at vertex \(2\) given by \(z\mapsto(z,-d_Mz)\) and \((z,y)\mapsto d_Mz+y\), so \(\mathcal R\) is hereditary and \(M\) is projective if and only if \(d_M\) is injective. Applying the quotient at vertex \(2\) by the image from vertex \(1\) to this resolution (and multiplying the degree-\(-1\) term by \(-1\)) represents \(i^*M\) by \(X^{\oplus r}\xrightarrow{d_M}Y\) in degrees \(-1,0\), so \(i^*M[t]\) has natural cohomology summands \((\ker d_M)[t+1]\) and \((\operatorname{coker}d_M)[t]\). Since \(\mathcal R\) is hereditary, every bounded complex splits into its shifted cohomologies, and testing \(i^*,i^!,j^*\) identifies \(\mathcal{B}\) as the common inverse image, giving a normalized \(s\)-recollement with \(i^!j_!k=k^{\oplus r}\ne0\).

Using the shift triangles \(k[t]\to0\to k[t+1]\) and Theorem~\ref{thm:glue}, both pairs in \(\mathcal{B}\) are complete:
\[
\begin{aligned}
 \mathcal S_{\mathcal{B}}&=\operatorname{add}\{\mathcal P[0],\mathcal P[2]\}, & \mathcal{U}_{\mathcal{B}}&=\operatorname{add}\{\mathcal S_{\mathcal{B}},S_2[4]\},\\
 \mathcal{T}_{\mathcal{B}}&=\operatorname{add}\{\mathcal R[0],\mathcal R[2],\mathcal R[3],S_2[4]\}, & \mathcal{V}_{\mathcal{B}}&=\operatorname{add}\{\mathcal R[0],\mathcal R[2],S_1[3],S_2[4]\},
\end{aligned}
\]
with core \(\mathcal{W}_{\mathcal{B}}=\mathcal{U}_{\mathcal{B}}\) (properly containing \(\mathcal S_{\mathcal{B}}\) because \(S_2[4]\in\mathcal{W}_{\mathcal{B}}\setminus\mathcal S_{\mathcal{B}}\)). Every \(M[1]\) lies in \(P_{\mathcal{B}}\) via \(M[0]\to0\to M[1]\) and the shifted resolution \(M[1]\to K[2]\to D[2]\). Conversely, any indecomposable summand \(L\) of \(Z\in P_{\mathcal{B}}\) of the form \(M[t]\) with \(t\ne1\) lies in \(\mathcal{U}_{\mathcal{B}}\cup\mathcal{T}_{\mathcal{B}}\) and hence vanishes under \(H_{\mathcal{B}}\); its projection idempotent therefore factors through \(\mathcal{W}_{\mathcal{B}}\), forcing \(L\in\mathcal{W}_{\mathcal{B}}\). Any morphism between objects of \(\mathcal R[1]\) factoring through \(\mathcal{W}_{\mathcal{B}}\) vanishes because \(\operatorname{Ext}^{<0}_{\mathcal R}=0\), yielding \(\mathcal{H}_{\mathcal{B}}\simeq\mathcal R\), and similarly \(\mathcal{H}_{\mathcal{A}}\simeq\mathcal{H}_{\mathcal{C}}\simeq\operatorname{vect}_k\). On \(M[1]\), the summand \((\ker d_M)[2]\) of \(i^*M[1]\) lies in \(\mathcal{W}_{\mathcal{A}}\) and vanishes under \(H_{\mathcal{A}}\), leaving \((\operatorname{coker}d_M)[1]\); the other five functors act degreewise by their definitions. Proposition~\ref{prop:twin-adj} yields the four adjunctions and three full embeddings, and \(I^!J_!k=k^{\oplus r}\ne0\) shows that the recollement does not split.
\end{proof}

Notice that for \(r\ge3\), for a finite-dimensional \(k\langle z,w\rangle\)-module \(L\) with \(z,w\) acting by \(F,G\in\operatorname{End}_k(L)\), the assignment
\[
 (L,F,G)\longmapsto (L,L;1,F,G,0,\ldots,0)[1]
\]
induces an exact fully faithful functor into \(\mathcal{H}_{\mathcal{B}}\) (the first arrow forces the two vertex components of a morphism to agree, and the next two impose the intertwining relations for \(z\) and \(w\)), so \(\mathcal{H}_{\mathcal{B}}\) is wild. Moreover, \(j_*k[0]=S_1[0]\notin P_{\mathcal{B}}\), and \(H_{\mathcal{B}}(S_1[0])=0\) whereas \(H_{\mathcal{A}} i^*(S_1[0])\simeq k^{\oplus r}[1]\); thus direct restriction fails even though all three hearts are abelian.

\begin{remark}\label{rem:kronecker-variant}
Replacing the twin cotorsion pairs on \(\mathcal{A}\) and \(\mathcal{C}\) in Proposition~\ref{thm:kronecker} by
\[
{\small\setlength{\arraycolsep}{3.5pt}
\begin{array}{c|cccc}
 &\mathcal S&\mathcal{T}&\mathcal{U}&\mathcal{V}\\ \hline
 \mathcal{A}&k[0],k[2],k[3]&k[0],k[3],k[4]&k[0],k[2],k[3],k[4]&k[0],k[4]\\
 \mathcal{C}&k[0],k[2],k[3]&k[0],k[3]&k[0],k[2],k[3]&k[0],k[3]
\end{array}}
\]
gives the same abelian recollement on \(\mathcal{H}_{\mathcal{A}},\mathcal{H}_{\mathcal{B}},\mathcal{H}_{\mathcal{C}}\) (with core \(\mathcal{W}_{\mathcal{B}}=\operatorname{add}\{\mathcal P[0],\allowbreak\mathcal R[3],\allowbreak S_2[4]\}\)), yet \(S_1[3],P_1[3]\in\mathcal{W}_{\mathcal{B}}\) satisfy \(j^*S_1[3]=j^*P_1[3]=k[3]\) while \(\operatorname{Hom}(S_1,P_1)=0\). Indeed, the glued classes in \(\mathcal{B}\) are
\[
\begin{aligned}
 \mathcal S_{\mathcal{B}}&=\operatorname{add}\{\mathcal P[0],\mathcal R[2],\mathcal P[3]\}, &
 \mathcal{T}_{\mathcal{B}}&=\operatorname{add}\{\mathcal R[0],\mathcal R[3],S_2[4]\},\\
 \mathcal{U}_{\mathcal{B}}&=\operatorname{add}\{\mathcal P[0],\mathcal R[2],\mathcal R[3],S_2[4]\}, &
 \mathcal{V}_{\mathcal{B}}&=\operatorname{add}\{\mathcal R[0],S_1[3],S_2[4]\}.
\end{aligned}
\] The shift triangles \(M[0]\to0\to M[1]\) and \(M[1]\to0\to M[2]\) show that \(\mathcal R[1]\subseteq P_{\mathcal{B}}\), every indecomposable object outside shift \(1\) lies in \(\mathcal{U}_{\mathcal{B}}\cup\mathcal{T}_{\mathcal{B}}\) and vanishes under \(H_{\mathcal{B}}\), and in \(\mathcal{A}\) the summand \((\ker d_M)[2]\) of \(i^*M[1]\) still lies in \(\mathcal{U}_{\mathcal{A}}\) and therefore vanishes under \(H_{\mathcal{A}}\). Thus fullness of \(j^*\) on \(\mathcal{W}_{\mathcal{B}}\) in Proposition~\ref{prop:lift} is sufficient but not necessary for \(\ker_{\mathrm{mor}}J^*=[\operatorname{Im} I_*]\).
\end{remark}

\section*{Declaration of generative AI and AI-assisted technologies in the manuscript preparation process}

During the preparation of this work the author used Google Antigravity (Gemini) in order to improve English phrasing and academic exposition, check internal notational and structural consistency, and assist with \LaTeX{} template formatting. After using this tool, the author reviewed and edited the content as needed and takes full responsibility for the content of the published article.

\bibliographystyle{elsarticle-num}
\bibliography{references}

\end{document}